\documentclass[11pt,a4paper,reqno,oneside]{amsart}
\usepackage[T1]{fontenc}
\usepackage{lmodern,amssymb,mathtools}
\usepackage[expansion=false]{microtype}
\usepackage[width=155mm,top=26mm,bottom=25mm,headheight=14pt,headsep=6mm,footskip=12mm]{geometry}
\usepackage{xcolor,fancyhdr}
\definecolor{navy}{HTML}{133F68}
\definecolor{ocean}{HTML}{006D72}
\definecolor{inkblue}{HTML}{18598F}
\definecolor{slate}{HTML}{405773}
\definecolor{fineRule}{HTML}{ABC6D3}
\usepackage[unicode,colorlinks=true,linktoc=all,bookmarksopen=true,
  linkcolor=inkblue,citecolor=ocean,urlcolor=inkblue,
  pdftitle={Distribution of large zeta sums},
  pdfauthor={Zikang Dong, Shengbo Zhao, Guang-Liang Zhou}]{hyperref}
\let\plainheadrule\headrule
\renewcommand{\headrule}{{\color{fineRule}\plainheadrule}}
\allowdisplaybreaks[2]

\usepackage{etoolbox}
\makeatletter
\patchcmd{\abstract}{\Small}{\normalsize\relpenalty=10000\binoppenalty=10000}{}{}
\patchcmd{\abstract}{\leftmargin3pc}{\leftmargin2pc}{}{}
\renewcommand{\@settitle}{%
  \begin{center}\LARGE\bfseries\color{navy}\@title\par\end{center}\vskip .72em}
\renewcommand{\@setauthors}{%
  \begingroup\centering\normalsize\upshape\color{slate}%
  \author@andify\authors\authors\par\endgroup
  \vskip 1.8em}
\patchcmd{\@setaddresses}{\scshape}{\upshape}{}{}
\patchcmd{\@setaddresses}{\footnotesize}{%
  \footnotesize\raggedright\leftskip=\normalparindent
  \hyphenpenalty=10000\relax}{}{}
\newcommand{\authoremail}[1]{\email{\href{mailto:#1}{#1}}}

\renewcommand{\section}{\@startsection{section}{1}%
  \z@{.8\linespacing\@plus.6\linespacing}{.5\linespacing}%
  {\normalfont\large\bfseries\centering\color{navy}}}
\renewcommand{\@secnumfont}{\bfseries}
\renewcommand{\subsection}{\@startsection{subsection}{2}%
  \z@{.6\linespacing\@plus.5\linespacing}{-.5em}%
  {\normalfont\bfseries\color{inkblue}}}

\newcommand{\papercontents}{%
  \begingroup
  \renewcommand{\contentsnamefont}{\large\bfseries\color{navy}}%
  \renewcommand{\tocsection}[3]{%
    \@ifnotempty{##2}{\textcolor{ocean}{%
      \@ifempty{##1}{\makebox[1.8em][l]{##2.}}{##1~##2.\enspace}}}##3}%
  \renewcommand{\tocsubsection}[3]{%
    \textcolor{ocean}{\makebox[2.6em][l]{##2.}}##3}%
  \renewcommand{\l@section}{\paperentry{0pt}{6.4pt}{\bfseries}{navy}}%
  \renewcommand{\l@subsection}{\paperentry{1.8em}{3pt}{\small}{slate}}%
  \tableofcontents
  \endgroup}
\newcommand{\paperentry}[6]{%
  \par\addvspace{#2}%
  \begingroup
    \leftskip=\dimexpr 2pc+#1\relax \rightskip=2pc\relax
    \parindent=0pt \parfillskip=0pt
    \hypersetup{linkcolor=#4}%
    #3\noindent #5\nobreak\hskip.6em
    {\color{fineRule}\leaders\hbox to .52em{\hss.\hss}\hfill}%
    \nobreak\hskip.5em\hbox to 1.25em{\hfil #6}\par
  \endgroup}
\makeatother
\newtheoremstyle{paper}{}{}{\itshape}{}{\bfseries\color{ocean}}{.}{.5em}{}
\theoremstyle{paper}
\newtheorem{theorem}{Theorem}
\newtheorem{lemma}[theorem]{Lemma}
\newtheorem{proposition}[theorem]{Proposition}
\newtheorem{conjecture}{Conjecture}
\newcommand{\PP}{\mathbb P}
\newcommand{\EE}{\mathbb E}
\newcommand{\R}{\mathbb R}
\newcommand{\C}{\mathbb C}
\newcommand{\dd}{\,\mathrm d}
\newcommand{\norm}[2]{\lVert #1\rVert_{#2}}
\newcommand{\Rea}{\operatorname{Re}}
\newcommand{\Ima}{\operatorname{Im}}
\newcommand{\arx}[1]{\href{https://arxiv.org/abs/#1}{arXiv:#1}}
\newcommand{\subhead}[1]{\par\medskip\noindent\textcolor{navy}{\textbf{#1.}}\enspace\ignorespaces}

\title{Distribution of large zeta sums}
\author{Zikang Dong}
\address[Zikang Dong]{School of Mathematical Sciences, Soochow University, Suzhou, China}
\authoremail{zikangdong@gmail.com}
\author{Shengbo Zhao}
\address[Shengbo Zhao]{School of Mathematical Sciences, Key Laboratory of Intelligent Computing
and Applications (Tongji University), Ministry of Education, Tongji University, China}
\authoremail{shengbozhao@hotmail.com}
\author{Guang-Liang Zhou}
\address[Guang-Liang Zhou]{College of Science, Nanjing Forestry University, Nanjing, China}
\authoremail{guangliangzhou@126.com}
\date{}

\begin{document}
\begin{abstract}
For $t$ chosen uniformly from $(T,2T)$, let
\[
 D(\tau)=\mathbb P\left(
 \max_{0\le x\le T}\left|\sum_{1\le n\le x}n^{it}\right|
    >e^\gamma\sqrt{T/\pi}\,\tau\right).
\]
Let $\log_j$ denote the $j$th iterated natural logarithm. We prove that
\[
 \log\frac1{D(\tau)}
 =\frac{e^\tau}{\tau}\left(\kappa+
       O\left(\frac{\log\tau}{\tau}\right)\right),
 \qquad \kappa=0.9937598\ldots ,
\]
uniformly as $\tau\to\infty$ with
$\tau\le\log_2 T-\log_3 T+\log(2/\kappa)$.

In fact, $\tau e^{-\tau}\log(1/D(\tau))\le\kappa+C/\tau$.
The constant $\kappa$ depends on the moments of a random Euler product
and the overshoot of an incomplete Fresnel integral.
For the upper bound on the probability we truncate the moment expansion
according to the product of all its indices. For the lower bound we
estimate the mean square of a centered dual sum with an even power
of the modulus of a short Dirichlet polynomial as weight. We also
determine the limiting distribution at fixed thresholds.

\medskip\noindent\small\raggedright\textcolor{ocean}{\emph{Keywords.}} Dirichlet polynomials, character sums,
large deviations, random~multiplicative~functions.
\end{abstract}
\maketitle
\pdfbookmark[1]{Contents}{contents}
\papercontents
\clearpage

\section{Introduction}\label{sec:intro}
Fix $T>2$. How often can a partial sum of $n^{it}$ be large if its
length is chosen after observing $t$? We give $(T,2T)$ normalized
Lebesgue measure $\PP_T$ and put
\begin{equation}\label{eq:def}
\begin{gathered}
 S_x(t)=\sum_{1\le n\le x}n^{it},\qquad
 M_T(t)=\max_{0\le x\le T}|S_x(t)|,\\
 m_T(t)=\frac{\sqrt\pi\,e^{-\gamma}}{\sqrt T}M_T(t),\qquad
 D(\tau)=\PP_T\{m_T(t)>\tau\}.
\end{gathered}
\end{equation}
The empty sum is zero. Thus all lengths from $0$ to $\lfloor T\rfloor$
occur in the maximum. We write $\gamma$ for Euler's constant,
$\log_1 x=\log x$ and $\log_{j+1}x=\log(\log_j x)$ wherever defined.

Let $I_0$ be the modified Bessel function of order zero, and set
\begin{equation}\label{eq:constants}
\begin{gathered}
 J=\int_0^2\frac{\log I_0(v)}{v^2}\dd v+
       \int_2^\infty\frac{\log I_0(v)-v}{v^2}\dd v,\\
 v_*=\sqrt{3\pi/2},\qquad
 \Delta=\frac1{\sqrt{2\pi}}\int_0^{v_*}
       \cos\left(\frac{\pi}{4}-\frac{v^2}{2}\right)\dd v-\frac12 .
\end{gathered}
\end{equation}

Put
\[
 \kappa=2\exp(-1-J-e^{-\gamma}\Delta),\qquad
 Q_T(\tau)=\frac{\tau}{e^\tau}\log\frac1{D(\tau)} .
\]
\begin{theorem}\label{thm:main}
There are absolute constants $C,C'>0$ such that, for all sufficiently
large $T$ and $\tau$ with
$\tau\le\tau_+(T):=\log_2T-\log_3T+\log(2/\kappa)$, we have
\begin{equation}\label{eq:main}
 -C'\frac{\log\tau}{\tau}\le Q_T(\tau)-\kappa\le \frac{C'}{\tau}.
\end{equation}
More generally, \eqref{eq:main} holds whenever $T$ and $\tau$ are
sufficiently large and
\begin{equation*}\tag{3a}\label{eq:range}
 \frac{\kappa}{2}e^\tau(\tau+C)\le\log T .
\end{equation*}
\end{theorem}

At $\tau=\tau_+(T)$ we have
\[
 \frac{2\log T}{\kappa e^\tau}-\tau
 =\log_3T-\log(2/\kappa)\longrightarrow\infty .
\]
Thus \eqref{eq:range} includes the right endpoint and, by monotonicity,
all smaller positive $\tau$ for large $T$. The sharper side of
\eqref{eq:main} is the lower bound on $D(\tau)$.

For any $0<c_1<\kappa<c_2$ there are $\tau_0,T_0$ such that for
$T\ge T_0$ and $\tau_0\le\tau\le\tau_+(T)$,
\begin{equation}\label{eq:bounds}
 \exp(-c_2 e^\tau/\tau)\le D(\tau)\le \exp(-c_1 e^\tau/\tau).
\end{equation}
The bounds in \eqref{eq:enclosures} give $\log(2/\kappa)=0.6994069\ldots$
and allow $c_1=0.99375980$ and $c_2=0.99375982$ in \eqref{eq:bounds}.

For fixed $x$, the dual sum associated with $S_x(t)$ has harmonic
coefficients and lower endpoint $t/(2\pi x)$.
Harper \cite[pp.~3--4]{Harper} discusses the distinction between
estimating a sum of prescribed length and taking the maximum inside
a moment. For the complementary problem of maximizing over $t$ with
$x$ fixed, see Dong, Wang and Zhang \cite[Theorems~1.3--1.5]{DWZ}.
The same dual endpoint appears in the moment estimates of Dong, Wang,
Zhang and Zhao \cite[\S3, (3.5)]{DWWZ}. In \eqref{eq:def} the endpoint
moves through every relevant stationary point. Resolving the transition
at $k=1$ is necessary to determine the constant in \eqref{eq:main}.

\subhead{Comparison with maximal character sums}
For a nonprincipal character $\chi$ modulo an odd prime $p$, put
\[
 m(\chi)=\frac{\pi e^{-\gamma}}{\sqrt p}
  \max_{1\le x\le p}\left|\sum_{n\le x}\chi(n)\right|,\qquad
 \Phi_p(\tau)=\PP_\chi\{m(\chi)>\tau\},
\]
where the $p-2$ nonprincipal characters have equal weight.
By Bober, Goldmakher, Granville and Koukoulopoulos
\cite[Theorem~1.1]{BGGK} and Theorem~\ref{thm:main}, respectively,
\begin{equation}\label{eq:comparison}
 -\log\Phi_p(\tau)\asymp\frac{e^\tau}{\tau},
 \qquad -\log D(\tau)\asymp\frac{e^\tau}{\tau}.
\end{equation}
For the first estimate in \eqref{eq:comparison} it suffices to take
$\tau\to\infty$ with $\tau=o(\log_2 p)$, and for the second we may
take $\tau\to\infty$ up to $\tau_+(T)$. In the original units of
$\sqrt p$ and $\sqrt T$, the respective slopes in the double logarithm
are $\pi e^{-\gamma}$ and $\sqrt\pi e^{-\gamma}$.

The constants admit a direct comparison. For $\tau\to\infty$ and
$\log_2 p-\tau\to\infty$, Dong, Wang, Zhang and Zhao
\cite[Theorem~1]{Char} obtain
$-\log\Phi_p(\tau)\sim\kappa_{\rm char}e^\tau/\tau$.
Changing their denominator $p-1$ to $p-2$ multiplies the proportion
by $(p-1)/(p-2)$ and changes its logarithm by $O(1/p)$. In our notation,
\[
 \kappa_{\rm char}=2e^{-1-J}\exp(-e^{-\gamma}\log 2),
 \qquad
 \kappa=2e^{-1-J}\exp(-e^{-\gamma}\Delta).
\]
The common factor is the one in the distribution of $|\zeta(1+it)|$
at level $e^\gamma\tau$ in Granville and Soundararajan
\cite[Theorem~1]{GS}. In P\'olya's Fourier expansion, the endpoint
$\alpha p$ enters through $1-e^{-2\pi i n\alpha}$. The associated
random Fourier series describes the limiting maximum
\cite[Theorem~1.4]{BGGK}. See also Hussain \cite[Theorem~1.3]{Hussain}
for convergence of the interpolated paths of each parity. Here the
cutoff meets $t/(2\pi k)$ for decreasing $k$. The incomplete Fresnel
integral describes each transition. The extra factor due to the height
in the limiting distribution is made explicit in
Proposition~\ref{prop:limit}.

\subhead{The maximum over heights}
The constant in \eqref{eq:main} leads to the following conjecture.
\begin{conjecture}\label{conj:max}
As $T\to\infty$,
\[
 \max_{T\le t\le2T}M_T(t)
  =\frac{e^\gamma}{\sqrt\pi}\sqrt T
    \bigl(\log_2T+\log_3T+C_0+o(1)\bigr),
 \qquad C_0=-\log\kappa .
\]
\end{conjecture}
Thus $C_0=1+J-\log 2+e^{-\gamma}\Delta=0.0062597\ldots$.
The prediction in \cite[\S1]{GS} for the normalized maximum of
$|\zeta(1+it)|$ has constant term $1+J-\log2$. In our setting the
additional term comes from the displacement $v_*$ in \eqref{eq:overshoot}.

For $1\le n\le T$ and $h\in\R$, partial summation gives
\[
 n^{-ih}S_n(t+h)=S_n(t)-ih\int_1^n S_u(t)(u/n)^{ih}\frac{\dd u}{u}.
\]
Consequently $m_T(t+h)\le(1+|h|\log T)m_T(t)$. A mesh of spacing
$(\log T)^{-2}$ recovers the maximum within a factor $1+O(1/\log T)$
using $T^{1+o(1)}$ heights. For comparison, take $N=T^{1+o(1)}$
independent observations with the limiting tail $G$ in
Appendix~\ref{sec:limit}. At $u_b=\log_2 T+\log_3 T+b$ with $b$ fixed,
the expected number of exceedances is
\[
 NG(u_b)=T^{1-\kappa e^b+o(1)}.
\]
Under independence, $1-(1-G(u_b))^N$ therefore tends to one for $b<C_0$
and to zero for $b>C_0$. The actual heights are dependent. Moreover,
$u_b-\tau_+(T)=2\log_3T+b-\log(2/\kappa)\to\infty$, and the absolute error
in Proposition~\ref{prop:limit} does not control such small probabilities.

A sufficient condition for Conjecture~\ref{conj:max} can be given
without a sampling assumption. For $\tau,\delta>0$, if $m_T(t_*)\ge\tau+\delta$ at one point
of $[T,2T]$, then $m_T(t)>\tau$ for
$|t-t_*|<\delta/(\tau\log T)$, by the preceding inequality with
$h=t_*-t$. Hence $D(\tau)\ge\min\{1,\delta/(T\tau\log T)\}$.
It would suffice to prove that eventually $D(u_b)>0$ for each $b<C_0$
and $D(u_b)=o(1/(T\log T\log_2T))$ for each $b>C_0$.
The second estimate would preclude an excess of any fixed size over
$u_b$. Taking $b$ arbitrarily close to $C_0$ would prove the conjecture.

\subhead{The two moment arguments}
Write $r=e^\tau$ and $s=r/\tau$. To bound the exceptional probability
from the initial segment by $O(\tau^2 e^{-2s})$, we retain
$K=\lceil e^{2s}\rceil$ stationary points. For a fixed cutoff, applying
\eqref{eq:mv} directly to the $q$th power of the full dual sum gives
a relative error $O(K^q/T)$ on $(T,2T)$. A sufficient condition for
this bound to tend to zero is $q\log K\le(1-\epsilon)\log T$ with
$\epsilon>0$ fixed. For $q\asymp r$ the left side has order
$e^{2\tau}/\tau$. This explains the scale of the endpoint
$\tfrac12(\log_2T+\log_3T)-2$ in
\href{https://arxiv.org/abs/2612.18715v2}{the earlier version}.

We first use smaller moments, with orders depending on the length of
the sum, to restrict the dual indices to integers with all prime
factors at most $y=r\tau^{10}$. The reciprocal sum over these integers
converges absolutely. The first stationary point then contributes
an Euler product translated by a bounded complex number. Its real
displacement determines the leading constant.

For the upper bound on $D(\tau)$, the relevant frequencies in a
$2q$th moment are $\log(m/n)$. Restricting $mn$ controls the smaller
of $m$ and $n$, which suffices to separate the nonzero frequencies
from zero. We take $q$ slightly below $\kappa r/2$. This leaves room
to discard large products and costs only a quadratic error in the
exponent of the probability.

For the lower bound we take $q$ slightly above $\kappa r/2$. We write
$q=km$ with $m=\lceil\tau\rceil$ and truncate the $k$th power of the
Euler product to a short polynomial $S$. Under the weight $|S|^{2m}$,
the complex Euler product concentrates near a positive real number.
We transfer this concentration to the heights by applying the mean
value theorem to $S^m$ times a centered polynomial. One further
mean square, that of $S^{m+1}$, lets us remove the weight by
H\"older's inequality. Appendix~\ref{sec:cutoffs} measures the cost
of both truncations. Proposition~\ref{prop:transition} identifies
the threshold in $2e^{-\tau}(\log T)/\kappa-\tau$ separating the
regimes in which $S$ retains almost all or almost none of the moment.

\section{Stationary points and dual cutoffs}\label{sec:stationary}
We use $\PP_I$ and $\EE_I$ for probability and expectation with respect
to normalized length on an interval $I$. We abbreviate $\PP_{(T,2T)}$
and $\EE_{(T,2T)}$ to $\PP_T$ and $\EE_T$, respectively.
For complex coefficients $a_n$,
the mean value theorem of Montgomery and Vaughan
\cite[Corollary~3]{MV} gives
\begin{equation}\label{eq:mv}
 \int_I\left|\sum_{n\le Y}a_n n^{-it}\right|^2\dd t
  =\bigl(|I|+O(Y)\bigr)\sum_{n\le Y}|a_n|^2 .
\end{equation}
Indeed the off-diagonal contribution is a difference of two Hilbert
forms, one at each endpoint. The frequencies $\log n$ have separation
$\gg 1/Y$.

Put $d(t)=\sqrt{t/(2\pi)}$, $z_t(n)=n^{-it}$ and, for $K\ge1$ integral,
\[
 b=\frac{t}{2\pi(K+1/2)},\qquad
 M_{T,K}(t)=\max_{b\le x\le T}|S_x(t)-S_b(t)|.
\]
The stationary points to the right of $b$ have indices $1,\ldots,K$.
We use the function
\begin{equation}\label{eq:fresnel}
 B(v)=\frac{e^{i\pi/4}}{\sqrt{2\pi}}\int_{-\infty}^v e^{-iw^2/2}\dd w.
\end{equation}
The Fresnel integral gives $B(+\infty)=1$, $B(-\infty)=0$ and
$B(-v)=1-B(v)$. For a complex sequence $z$ define
\begin{equation}\label{eq:HK}
 H_K(z)=\max_{1\le k\le K}\sup_{v\in\R}
 \left|\sum_{k<m\le K}\frac{z(m)}m+\frac{z(k)}k B(v)\right|.
\end{equation}
We refer to the expression indexed by $k$ as the $k$th window.

\subhead{A uniform approximation}
For all sufficiently large $T$ we have
\begin{equation}\label{eq:stat}
 \sup_{T<t<2T}\left|\frac{M_{T,K}(t)}{d(t)}-H_K(z_t)\right|
 \le T^{-1/40}
 \qquad(1\le K\le T^{1/100}).
\end{equation}
We give details of the dependence on $K$. Set
\[
 A=T^{1/20},\qquad n_k=\frac{t}{2\pi k},\qquad
 w_k(x)=\frac{2\pi k(x-n_k)}{\sqrt t},\qquad
 \theta=t\log(t/(2\pi))-t-\pi/4 .
\]
With $\epsilon=A/\sqrt t$ we have $(2K+1)\epsilon<1$ uniformly in
\eqref{eq:stat}. Thus $b<n_K(1-\epsilon)$,
$n_{k+1}(1+\epsilon)<n_k(1-\epsilon)$ for $k<K$, and
$n_1(1+\epsilon)<T$. The intervals $-A<w_k(x)\le A$ are disjoint
and occur in order $K,K-1,\ldots,1$ as $x$ increases.

For an integer $n$ in the $k$th interval, put $w=w_k(n)$. The identity
$n=n_k(1+w/\sqrt t)$ yields
\[
 t\log n-2\pi kn
 =\theta+\pi/4-t\log k-w^2/2+O(A^3/\sqrt T).
\]
The exponential is unchanged by the subtraction. There are
$O(1+A\sqrt T/k)$ terms, spaced $2\pi k/\sqrt t$ apart in $w$.
Since the variation of $e^{-iw^2/2}$ on $[-A,A]$ is $A^2$, replacing
the sum by its integral divided by the spacing costs $O(1+A^2)$
before normalization, uniformly in the upper limit. It follows that,
for $-A\le v\le A$,
\begin{align*}
 \frac{e^{-i\theta}}{d(t)}
 \sum_{-A<w_k(n)\le v}n^{it}
 &=\frac{z_t(k)}k\bigl(B(v)-B(-A)\bigr)\\
 &\quad+O\left(\frac{A^4}{k\sqrt T}+\frac{A^3}T+
                \frac{1+A^2}{\sqrt T}\right).
\end{align*}

In each intervening gap the derivative $t/(2\pi x)$ is monotone and
stays at distance $\gg A/\sqrt T$ from the integers. At the boundaries
of the windows it equals $k/(1\pm\epsilon)$, and at $b,T$ its values are
$K+1/2$ and $t/(2\pi T)\in(1/(2\pi),1/\pi)$. The Kusmin--Landau
inequality \cite[Theorem~2.1]{GK} bounds the sum over any subinterval
of a gap by $O(\sqrt T/A)$. Integration by parts in \eqref{eq:fresnel}
gives $|B(-v)|=|1-B(v)|\le 2/(v\sqrt{2\pi})$ for $v>0$.

If $|w_k(x)|\le A$, all windows of index $m>k$ have been completed.
Adding their contributions to the partial window gives
\[
 \frac{e^{-i\theta}}{d(t)}(S_x(t)-S_b(t))
 =\sum_{k<m\le K}\frac{z_t(m)}m+\frac{z_t(k)}k B(w_k(x))
    +O(\mathcal R),
\]
where
\[
 \mathcal R=\frac{A^4\log(2K)}{\sqrt T}+\frac{KA^3}{T}
 +\frac{K(1+A^2)}{\sqrt T}+\frac{K+\log(2K)}{A}.
\]
A cutoff in a gap changes the normalized sum by $O(1/A)$ from the
nearest window boundary. Conversely, every $v\in[-A,A]$ is realized
by a real $x$ in the closure of the $k$th interval, and the rest of
the curve lies within $O(1/(kA))$ of its values at $\pm A$.
Taking both suprema costs $O(\mathcal R)$. For $K\le T^{1/100}$
we have $\mathcal R\ll T^{-1/25}$, which proves \eqref{eq:stat}.

\subhead{The initial segment}
The following estimate has no logarithmic loss, a point of importance
when $\tau$ grows slowly.
\begin{equation}\label{eq:max}
 \frac1T\int_T^{2T}\max_{0\le x\le Y}|S_x(t)|^2\dd t\ll Y
 \qquad(1\le Y\le T).
\end{equation}
We recall the frequency localization argument of
\cite[\S3.3]{DWZhigh}. Choose $\varphi\ge0$ smooth with integral one
and support in $(-1/10,1/10)$. In the angular frequency variable put
\[
 f(\xi)=\sum_{n\le Y}T\varphi\bigl(T(\xi-\log n)\bigr).
\]
Consecutive frequencies have spacing at least $1/(n+1)\ge 1/T$.
The supports are disjoint, so $\int |f|^2\ll TY$.
Ending a frequency interval in the appropriate gap, with its left
endpoint below the support of $f$, gives the inverse transform
$S_x(t)\int\varphi(v)e^{ivt/T}\dd v$ up to a fixed normalization.
For $T<t<2T$ the integral has real part at least $\cos(1/5)$.
Applying the real-line Carleson--Hunt inequality
\cite[Theorem~1.1]{HL} to the inverse Fourier transform of $f$ and
then using Plancherel's theorem gives \eqref{eq:max}.

The inequality
$|M_T(t)-M_{T,K}(t)|\le\max_{0\le x\le b}|S_x(t)|$
follows by comparing the sums for $x\ge b$ and bounding the remaining
ones directly. Although $b$ depends on $t$, it is at most
$Y=T/(\pi(K+1/2))$. Using this deterministic $Y$ in \eqref{eq:max}
yields, in the range of \eqref{eq:stat},
\begin{equation}\label{eq:initial}
 \left\|\frac{M_T-M_{T,K}}{\sqrt T}\right\|_{L^2(\PP_T)}
 \ll K^{-1/2}.
\end{equation}
Since $d(t)\asymp\sqrt T$, Chebyshev's inequality and \eqref{eq:stat}
give, for each $\tau\ge1$, an exceptional set $E_0$ such that
\begin{equation}\label{eq:exception}
 \PP_T(E_0)\ll\frac{\tau^2}{K},\qquad
 \left|\frac{M_T(t)}{d(t)}-H_K(z_t)\right|
 \le\tau^{-1}+T^{-1/40}\quad(t\notin E_0).
\end{equation}

\subhead{The real displacement}
We claim that
\begin{equation}\label{eq:overshoot}
 \max_{v\in\R}\Rea(B(v)-1)=\Rea B(v_*)-1=\Delta .
\end{equation}
Indeed $\sqrt{2\pi}\,\Rea B'(v)=\cos(v^2/2-\pi/4)$, whose first
positive zero is $v_*$. To compare consecutive maxima on $v>0$,
substitute $u=v^2/2-\pi/4$. The change, up to a positive factor, is
the integral of $\cos u/\sqrt{2u+\pi/2}$ over a period beginning at
$\pi/2+2j\pi$, $j\ge0$. Pair $u$ in the first half with $u+\pi$ in the
second. The negative half has the larger weight, so the maxima decrease.
For $v\ge v_*$ the tail estimate gives
$\Rea B(v)\ge1-2/(v_*\sqrt{2\pi})>1/2$. On $[0,v_*]$ the real part
increases from $1/2$. The identity $B(-v)=1-B(v)$ now disposes of
the negative half-line. We shall also use
\begin{equation}\label{eq:boundedB}
 \sup_{v\in\R}|B(v)|\le2 .
\end{equation}
For $|v|\le1$ integrate from zero, and for $|v|>1$ use the tail bound.

\section{High moments for harmonic coefficients}\label{sec:random}
Let the $X(p)$ be independent and uniform on the unit circle, and
extend them by complete multiplicativity, with $X(1)=1$. For $a<1$ put
\[
 L_{y,a}=\prod_{p\le y}(1-X(p)p^{-1+a})^{-1},\qquad
 B_y(a)=\prod_{p\le y}(1-p^{-1+a})^{-1}.
\]
We abbreviate $L_y=L_{y,0}$ and $B_y=B_y(0)$.
We use $\norm{F}{p}=(\EE|F|^p)^{1/p}$ for random variables.
Unique factorization gives $\EE X(m)\overline{X(n)}={\bf1}_{m=n}$.
Thus, for an integer $q\ge1$, the $2q$th moment of an absolutely
convergent sum $\sum a_nX(n)$ is the sum of the squared moduli of
the coefficients of its $q$th power. In particular, increasing
coefficient moduli and replacing their phases by $1$ can only increase
this moment.

\subhead{A weighted estimate}
Let $\mathcal S(y)$ be the set of positive integers with no prime
factor exceeding $y$, including $1$. Write
\[
 r=e^\tau,\qquad \alpha=\frac{19\log_2\tau}{20\tau}.
\]
Uniformly for integers $1\le q\le3r$, real $y\ge2$, $N\ge1$ and
$\mathcal A\subset\{n\in\mathcal S(y):n>N\}$, we have as $\tau\to\infty$
\begin{equation*}\tag{14a}\label{eq:rankin}
 \left\|\sum_{n\in\mathcal A}\frac{X(n)}n\right\|_{2q}
 \le N^{-\alpha}
 \norm{L_{y,\alpha}}{2q}
 \le N^{-\alpha}\tau^{1+o(1)}.
\end{equation*}
The first inequality follows from $1/n\le N^{-\alpha}n^{-1+\alpha}$
and the coefficient comparison above. For each finite $y$ the expanded
product converges absolutely once $\alpha<1$.

For the second inequality put $P=r\tau^{10}$. Bound each factor
with $p\le P$ by its maximum modulus. Relative to the ordinary Mertens
product the increase in the logarithm is at most
\[
 \sum_{p\le P}\frac{p^\alpha-1}{p}+O(1)
 \ll 1+\alpha P^\alpha\log P
 \ll 1+(\log_2\tau)(\log\tau)^{19/20}=o(\log\tau).
\]
Indeed $\alpha\log P=(19/20)\log_2\tau+o(1)$, and
$\sum_{n\ge2}n^{-2+2\alpha}\ll1$ for $\alpha\le1/4$.
Here we used Mertens' estimates \cite[Theorems~13 and 26]{Tao},
which also give $B_P\ll\tau$. In particular,
$B_P(\alpha)\le\tau^{1+o(1)}$.

For $p>P$ we have $qp^{-1+\alpha}=o(1)$ uniformly. Since
$\binom{q+\nu-1}{\nu}\le q^\nu$,
\[
 \EE|1-X(p)p^{-1+\alpha}|^{-2q}
 =\sum_{\nu\ge0}\binom{q+\nu-1}{\nu}^{\!2}p^{-2\nu(1-\alpha)}
 \le (1-q^2p^{-2+2\alpha})^{-1}.
\]
Thus the contribution of these primes to the logarithm of the norm is
\[
 \frac1{2q}\sum_{P<p\le y}\log\EE|1-X(p)p^{-1+\alpha}|^{-2q}
 \ll qP^{-1+2\alpha}\ll\tau^{-9}.
\]
Independence proves \eqref{eq:rankin}.

\subhead{Euler products and bounded translates}
Set
\[
 f(v)=\log I_0(v)-v{\bf1}_{\{v\ge2\}},\qquad
 J_1=\int_0^\infty f(v)\log(v/2)\frac{\dd v}{v^2},\qquad
 b_1=J_1+\tfrac12 J^2 .
\]
Then $J=\int_0^\infty f(v)\dd v/v^2$. Both integrals converge
absolutely. Indeed $f(v)=O(v^2)$ at zero by the power series for
$I_0$, and $f(v)=O(\log(2v))$ at infinity by its integral
representation and the lower bound given below.

\begin{lemma}\label{lem:shift}
Let $q$ tend to infinity through the positive integers and put
$\ell=\log q$. Uniformly for $y\ge q\ell^8$ and $w\in\C$ with
$|w|\le C$ for fixed $C$, we have
\begin{align}
 e^{-\gamma}\norm{L_y}{2q}
  &=\ell+J+b_1/\ell+O(\ell^{-2}),\label{eq:product}\\
 \norm{L_y+w}{2q}
  &=e^\gamma(\ell+J)+\Rea w+O_C((\log\ell)/\ell).
   \label{eq:shift}
\end{align}
\end{lemma}

\begin{proof}
\emph{The unshifted product.}
Let $d_q(n)$ count ordered factorizations of $n$ into $q$ positive
integers. The coefficient identity
\[
 \EE|L_y|^{2q}=\sum_{n\in\mathcal S(y)}\frac{d_q(n)^2}{n^2}
\]
expresses the moment in terms of the sum in \cite[(11)]{GS} with $\delta=1$ and $k=q$.
The higher order expansion of Dong \cite[Proposition~3.1 and (1.5)
in the preprint]{Dong} gives \eqref{eq:product} with his first two
coefficients $C_0=J$ and $C_1=J_1$. Indeed, take $k=q$ and
$y'=\min(y,q^{3/2})$ there, so that $q/y'\le\ell^{-8}$ for large $q$.
If $y>y'$, the remaining primes contribute
$O(q\sum_{p>q^{3/2}}p^{-2})=O(q^{-1/2})$ to the logarithm of the norm.
We include the calculation to specify the error needed at nearby
moment orders in Section~\ref{sec:concentration}. For \eqref{eq:shift}
we also estimate the argument of the product under the moment weight.

For $p>\sqrt q$, expanding the logarithm of the local factor
uniformly in its argument gives
\[
 \log\EE|1-X(p)/p|^{-2q}=\log I_0(2q/p)+O(q/p^2).
\]
For $p\le\sqrt q$, divide the local moment by $(1-1/p)^{-2q}$.
The quotient is at most one and at least $c/q$, as is seen by
restricting $|\arg X(p)|\le1/q$. Subtracting $\log B_q$ after taking
the $2q$th root gives
\[
 \log\norm{L_y}{2q}-\log B_q
 =\frac{1}{2q}\sum_{\sqrt q<p\le q^{3/2}}f(2q/p)
      +O(\ell^{-8}+\ell/\sqrt q).
\]
Here the subtraction for $\sqrt q<p\le q$ contributes $-2q/p$
inside the sum, up to $O(q/p^2)$. Moving the upper endpoint from
$y$ to $q^{3/2}$ costs $O(q/\min(y,q^{3/2}))$ after normalization,
by the bound on $f$ at zero.

Apply the prime number theorem in the form
$\pi(x)=\operatorname{Li}(x)+O(x/\log^5 x)$ separately on either
side of $q$, assigning $p=q$ to the range $p\le q$.
Away from the jump at $2$ we have $|f'(v)|\le1$ by the integral
representation of $I_0$. Partial summation gives a normalized error
\[
 \ll \ell^{-5}+\int_{\sqrt q}^{q^{3/2}}\frac{\dd x}{x\log^5 x}
 \ll\ell^{-4}.
\]
Putting $v=2q/x$ leaves the integral of
$f(v)/(v^2\log(2q/v))$ from $2/\sqrt q$ to $2\sqrt q$. In this range
\[
 \frac1{\log(2q/v)}=\frac1\ell+\frac{\log(v/2)}{\ell^2}
     +O\left(\frac{\log^2(v/2)}{\ell^3}\right).
\]
The bounds at zero and infinity allow us to extend the integrals
of the first two terms to $(0,\infty)$ with error $O(\ell^{-3})$,
and the integrated remainder has the same order. Hence
\[
 \log\norm{L_y}{2q}=\log B_q+J/\ell+J_1/\ell^2+O(\ell^{-3}).
\]
The same prime number theorem gives
$\sum_{p\le q}p^{-1}=\log\ell+c_1+O(\ell^{-4})$ by partial summation.
The tail of the higher prime powers in $\log B_q$ is $O(1/q)$,
and Mertens' theorem identifies the constant. Thus
$\log B_q=\gamma+\log\ell+O(\ell^{-4})$.
On exponentiating we obtain \eqref{eq:product}, including the term
$J^2/(2\ell)$ from the exponential.

\medskip
\noindent\emph{Reduction to a shorter product.}
For any $q\le z\le y$ we have $L_y/L_z=e^V$, where
\[
 V=\sum_{z<p\le y}\sum_{\nu\ge1}\frac{X(p)^\nu}{\nu p^\nu}.
\]
The summands indexed by $p$ are independent, centered and bounded
in modulus by $2/p$. Hoeffding's lemma gives
$\EE e^{a\Rea V},\,\EE e^{a\Ima V}\le\exp(O(a^2/z))$ for real $a$.
Integrating the corresponding tail estimates gives
$\norm{V}{4q}\ll\sqrt{q/z}$, and $\norm{e^{\Rea V}}{4q}\le e^{O(q/z)}$.
Using $|e^V-1|\le |V|(1+e^{\Rea V})$, H\"older's inequality and
independence, we obtain
\begin{equation*}\tag{16a}\label{eq:primetail}
 \norm{L_y-L_z}{2q}
 =\norm{L_z}{2q}\norm{e^V-1}{2q}
 \ll \norm{L_z}{2q}\sqrt{q/z}\qquad(q\le z\le y).
\end{equation*}
For the rest of this proof fix $z=q\ell^8$. By \eqref{eq:product}
the right side of \eqref{eq:primetail} is then $O(\ell^{-3})$.

\medskip
\noindent\emph{The argument under the moment weight.}
Let $W=|L_z|$, $D_*=\norm{L_z}{2q}$ and
$\dd\PP_*=(W/D_*)^{2q}\dd\PP$. Under $\PP_*$ the prime variables
are still independent. Write $\theta_p=\arg X(p)\in[-\pi,\pi]$ and
$\phi_p=\arg\bigl((1-X(p)/p)^{-1}\bigr)$, taking principal arguments. Then
$L_z=We^{i\Theta}$ with $\Theta=\sum_{p\le z}\phi_p$.
For $p\le q$ the density of $\theta_p$ is proportional to
\[
 \left(1+\frac{2p(1-\cos\theta_p)}{(p-1)^2}\right)^{-q}.
\]
The logarithm of the expression in parentheses is comparable to
$\theta_p^2/p$. Integrating over $|\theta_p|\le\sqrt{p/q}$ shows
that the normalizing integral is $\gg\sqrt{p/q}$. The density is
therefore $\ll\sqrt{q/p}\exp(-cq\theta_p^2/p)$.
Since $|\phi_p|\le 2|\theta_p|/p$, Gaussian integration yields
\[
 \EE_*|\phi_p|^{2m}\le\left(\frac{C_1}{pq}\right)^m
                   \frac{(2m)!}{m!}\qquad(m\ge1).
\]
For $p\le q$, symmetry and the exponential series thus give
$\EE_*e^{a\phi_p}\le\exp(C_1a^2/(pq))$ for real $a$.
For $p>q$ we have $|\phi_p|\le2/p$, so by symmetry
$\EE_*e^{a\phi_p}\le \cosh(2a/p)\le e^{2a^2/p^2}$.
Since $\sum_{p>q}p^{-2}\ll1/q$, independence gives, for $a\ge0$,
\begin{equation*}\tag{16b}\label{eq:angle}
 \EE_* e^{a|\Theta|}\le 2\exp(C_2a^2\log\ell/q),
 \qquad \EE_*\Theta^2\ll(\log\ell)/q .
\end{equation*}
The second estimate follows by summing the variances. Both bounds
hold with any cutoff $z\ge q$ under the corresponding weight
$|L_z|^{2q}/\norm{L_z}{2q}^{2q}$.

\medskip
\noindent\emph{The translation.}
Let $\mathcal G=\{W\ge D_*-2C-2\}$. On $\mathcal G$ we have
$W=D_*+O_C(\log\ell)$ by $W\le B_z=e^\gamma\ell+O(\log\ell)$
and \eqref{eq:product}. Expanding the logarithm and using
$|e^{-i\Theta}-1|\le|\Theta|$ gives
\[
 2q\log\frac{|L_z+w|}{W}
 =\frac{2q\Rea w}{D_*}
   +O_C\left(\frac{q\log\ell}{\ell^2}+\frac{q|\Theta|}{\ell}\right).
\]
For an upper bound, exponentiate and integrate over $\mathcal G$
under $\PP_*$. By \eqref{eq:angle} the last term costs a factor
$\exp(O_C(q\log\ell/\ell^2))$. On $\mathcal G^c$, the shifted
moment under the original law, divided by $D_*^{2q}$, is at most
$\exp(-2q(C+2)/D_*)$, negligible even for $\Rea w=-C$.
For a lower bound restrict to $\mathcal G\cap\{|\Theta|\le1/\ell\}$.
Its $\PP_*$-probability tends to one by \eqref{eq:angle} and
$\PP_*(\mathcal G^c)\le\exp(-2q(2C+2)/D_*)$. Consequently
\[
 \log\frac{\EE|L_z+w|^{2q}}{D_*^{2q}}
 =\frac{2q\Rea w}{D_*}+O_C(q\log\ell/\ell^2).
\]
Taking roots gives $D_*+\Rea w+O_C((\log\ell)/\ell)$ for the norm.
The reduction from $y$ to $z$ now proves \eqref{eq:shift}.
\end{proof}

\subhead{Bounds for the constants}
We prove $1/2<\kappa<2$ without numerical integration.
For $0\le v\le2$ we have $\log I_0(v)\ge v^2/4-v^4/32$.
For $v\ge2$, integrate $e^{v\cos\theta}/\pi$ over
$0\le\theta\le1/\sqrt v$ to obtain $I_0(v)\ge e^{v-1/2}/(\pi\sqrt v)$.
It follows that
\[
 J\ge\frac5{12}-\frac{\tfrac12+\log\pi}{2}
                   -\frac{1+\log 2}{4}>-1 .
\]
Since $\Delta\ge0$ by \eqref{eq:overshoot}, this gives $\kappa<2$.
Conversely, the series for $I_0$ gives $I_0(v)\le e^{v^2/4}$, and
the integral representation shows that $e^{-v}I_0(v)$ decreases.
Thus $\log I_0(v)-v\le\log I_0(2)-2\le-1$ for $v\ge2$, whence
$J\le 1/2-\int_2^\infty v^{-2}\dd v=0$.
As $\Delta\le v_*/\sqrt{2\pi}-1/2=(\sqrt3-1)/2$, we have
\[
 \kappa\ge 2\exp\big(-(1+\sqrt3)/2\big)>1/2 .
\]
For the numerical values in the introduction, Appendix~\ref{sec:numeric}
gives
\begin{equation}\label{eq:enclosures}
\begin{aligned}
 -0.396179347 &< J       < -0.396179337,\\
  0.170246050925 &< \Delta < 0.170246050926,\\
  0.993759809 &< \kappa  < 0.993759819,\\
  0.006259732 &< C_0     < 0.006259742 .
\end{aligned}
\end{equation}
The first page of \cite{GS} gives $-0.3953997$ for the integral
denoted here by $J$. This decimal lies outside \eqref{eq:enclosures}.
Likewise, \cite[p.~1761, (1.3)]{BGGK} prints $0.088546\ldots$ for
$A$. The defining integral gives $A=\log 2-1-J=0.0893265\ldots$,
in agreement with \cite{Char}.

\section{Proof of Theorem~1}\label{sec:tail}

Throughout we assume \eqref{eq:range}. We shall choose the absolute
constant $C$ at the end of the proof. Write
\[
 L=\log T,\qquad r=e^\tau,\qquad s=r/\tau,\qquad
 d=e^{-\gamma}\Delta .
\]
In particular $r\tau\le 2L/\kappa$ and
$\log(\kappa/2)+J+d=-1$. Let
\[
 I=((2-\tau^{-2})T,2T)
\]
and let $I'$ denote either $I$ or $(T,2T)$. We use normalized
Lebesgue measure on both intervals and write
$\norm{F}{p,I'}=(\EE_{I'}|F|^p)^{1/p}$. A subscript $T$ denotes
the full interval. Positive constants denoted by $c$ may decrease
from line to line.

\subsection{Reduction to smooth numbers}\label{sec:smooth}
Put
\[
 y=r\tau^{10},\qquad u=\frac{5\tau\log\tau}{\log_2\tau},\qquad
 M=\lceil e^u\rceil,\qquad K=\lceil e^{2s}\rceil .
\]
We have $y<M<K$ for large $\tau$. Since $s/L\ll\tau^{-2}$,
$K=T^{o(1)}$ and \eqref{eq:exception} applies. For
$\alpha=19\log_2\tau/(20\tau)$ the estimate for $B_P(\alpha)$ in
the proof of \eqref{eq:rankin}, with $P=y$, gives
\begin{equation*}\tag{17a}\label{eq:smoothmass}
 \sum_{\substack{n>M\\n\in\mathcal S(y)}}\frac1n
 \le M^{-\alpha} B_y(\alpha)\le\tau^{-15/4+o(1)} .
\end{equation*}
Here $\alpha u=(19/4)\log\tau$. This estimate holds with absolute values
and will allow us to complete the sums over $\mathcal S(y)$.

For $F(z)=\sum_{n\le W}a_n z(n)$, apply \eqref{eq:mv} to
$F(z_t)^q$, where $z_t(n)=n^{-it}$. Identifying the diagonal by
multiplicative orthogonality gives, for every integer $q\ge1$,
\begin{equation}\label{eq:transfer}
 \EE_{I'}|F(z_t)|^{2q}
  =\bigl(1+O(W^q/|I'|)\bigr)\EE|F(X)|^{2q}.
\end{equation}

\subhead{Two families of partial sums}
Set $Q=r\log_2\tau/(100\log\tau)$. We claim that, outside a set
of $\PP_T$-probability $\ll\exp(-cQ\log\tau)$,
\begin{equation*}\tag{18a}\label{eq:alltails}
 \max_{M\le a<b\le K}\left|\sum_{a<n\le b}n^{-1-it}\right|
 +\max_{0\le a<b\le M}
     \left|\sum_{\substack{a<n\le b\\n\notin\mathcal S(y)}}n^{-1-it}\right|
 \ll\tau^{-2}.
\end{equation*}
It suffices to consider integer endpoints. For the first maximum put
\[
 N_j=\lceil\exp(2^ju)\rceil,\qquad q_j=\lfloor Q/2^j\rfloor
 \qquad(j\ge0).
\]
For $N_j<K$ we have $2^ju<2s$, so that
\[
 \frac Q{2^j}>\frac{Qu}{2s}=\frac{\tau^2}{40},\qquad
 q_j\log N_{j+1}\le 2Qu+o(L)=\frac{r\tau}{10}+o(L)<\frac L2 .
\]
Indeed $r\tau/10\le L/(5\kappa)$ and $\kappa>1/2$ by
Section~\ref{sec:random}.
In particular $2^jq_j\ge Q/2$ even in the last block.

For $N_j\le a<b\le\min(N_{j+1},K)$, apply \eqref{eq:transfer} with
$W\le N_{j+1}$ and then \eqref{eq:rankin} with $N=N_j$ and prime
cutoff $K$. Every index under consideration belongs to
$\mathcal S(K)$. We obtain
\[
 \left\|\sum_{a<n\le b}n^{-1-it}\right\|_{2q_j,T}
 \le\tau^{1+o(1)-(19/4)2^j}.
\]
After division by $2^{-j}\tau^{-2}$ the right side is at most
$\tau^{-2^j}$, uniformly in $j$. Markov's inequality gives a
probability at most $\exp(-Q\log\tau)$ for each pair of endpoints.
Now $2\log K=4s+o(1)=o(Q\log\tau)$, since
$Q\log\tau/s=\tau\log_2\tau/100$. We may therefore take the union
over all pairs. Each interval meets each block in at most one
subinterval, and the thresholds sum to $2\tau^{-2}$.

For the second maximum the random counterpart of each sum has
$2q_0$th norm at most
\[
 \norm{L_M-L_y}{2q_0}
 \ll B_y\sqrt{q_0/y}\ll \tau^{-4}
\]
by coefficient comparison and \eqref{eq:primetail}. Indeed $L_M-L_y$
contains every omitted index with coefficient $1/n$, and
$q_0\le y<M$. Since $q_0\log M\le Qu+o(L)<L/2$, we may apply
\eqref{eq:transfer} at length $M$. Markov's inequality at level
$\tau^{-2}$ and a union over at most $M^2$ pairs give \eqref{eq:alltails}.

\subhead{The smooth windows}
For $1\le j\le M$, $b=B(v)$ and $z=X$ or $z=z_t$ put
\[
 F_{j,b}(z)=\sum_{\substack{n>j\\ n\in\mathcal S(y)}}\frac{z(n)}n
   +{\bf1}_{j\in\mathcal S(y)}\frac{b\,z(j)}j,\qquad
 Y(t)=e^{-\gamma}\max_{j\le M}\sup_{v\in\R}|F_{j,B(v)}(z_t)|.
\]
All these sums converge absolutely. For $j\le M$, compare the
$j$th window in \eqref{eq:HK} with $F_{j,B(v)}(z_t)$ using
\eqref{eq:alltails} and \eqref{eq:smoothmass}. If $j\notin\mathcal S(y)$,
the discarded endpoint term has modulus at most $2/y$ by
\eqref{eq:boundedB}. For $M<j\le K$ the whole window in \eqref{eq:HK}
has modulus $O(\tau^{-2})+2/M$. Taking maxima in both directions
gives $|e^{-\gamma}H_K(z_t)-Y(t)|\ll\tau^{-2}$ outside the same
exceptional set.

Since $m_T(t)/\sqrt{t/(2T)}=e^{-\gamma}M_T(t)/d(t)$, where
$d(t)=\sqrt{t/(2\pi)}$ as in Section~\ref{sec:stationary},
\eqref{eq:exception} now gives a set $E$ and an absolute $C_1$ with
\begin{equation*}\tag{18b}\label{eq:bridge}
 \begin{aligned}
  \PP_T(E)&\ll \tau^2e^{-2s}+e^{-cQ\log\tau},\\
  \left|\frac{m_T(t)}{\sqrt{t/(2T)}}-Y(t)\right|
        &\le C_1/\tau\qquad(t\notin E).
 \end{aligned}
\end{equation*}
The bound $T^{-1/40}=o(1/\tau)$ follows from \eqref{eq:range}.
In particular, $\PP_T(E)\le\exp(-(2+o(1))s)$.

\subsection{The upper bound on the probability}\label{sec:upper}
We take
\[
 w=\sqrt{\frac{\log\tau}{\tau}},\qquad
 q=\left\lfloor\frac{\kappa r}{2}e^{-32w}\right\rfloor,\qquad
 H=T^{1-w},\qquad a=w/\tau,\qquad A_0=e^\gamma\tau .
\]
The factor $e^{-32w}$ makes it possible to truncate the moment
expansion while keeping a sufficiently large moment order.

\subhead{Truncating the product of the indices}
Write $F=F_{j,b}=\sum c_nz(n)$ for one of the smooth windows.
Uniformly in $j$ and $b$, we have
\[
 \sum_n|c_n|n^a\le B_y(a)+2\le A_0 e^{w+13w^2},\qquad
 \sum_n|c_n|\le B_y+2\le A_0 e^{11w^2}.
\]
Indeed $\log y=\tau+10\log\tau$, so
$\log(B_y/A_0)\le(10+o(1))w^2$ by Mertens' theorem.
The contribution of prime powers of degree at least two to
$\log(B_y(a)/B_y)$ is $O(a)$, by summing
$O(a(\log p)p^{-2+2a})$. Since $a\log y=o(1)$, the remaining terms give
\[
 \sum_{p\le y}\frac{p^a-1}p
 \le (a+a^2\log y)\sum_{p\le y}\frac{\log p}{p}
 \le w+(1+o(1))w^2 .
\]
Here we used $e^x-1\le x+x^2$ on $[0,1]$ and
$\sum_{p\le y}(\log p)/p=\log y+O(1)$. Adding $2$ to the products
costs $O(1/\tau)=o(w^2)$ in their logarithms.

Write $F(z)^q=\sum_{m\ge1}a_m z(m)$. Absolute convergence and
multiplicative orthogonality give
\[
 \EE_{I'}|F(z_t)|^{2q}-\EE|F(X)|^{2q}
   =\sum_{m\ne n}a_m\overline{a_n}\,\EE_{I'}(m/n)^{-it}.
\]
Thus the entire diagonal cancels before we split the sum at $mn=H^2$.
By \eqref{eq:range} we have
\[
 \frac{a\log H}{q}\ge w(1-w)e^{32w}
     =w+31w^2+O(w^3)\ge w+30w^2
\]
for large $\tau$. Bounding the averaging factor by one, we majorize
the part with $mn>H^2$ by
\[
 \sum_{mn>H^2}|a_ma_n|
 \le H^{-2a}\left(\sum_m |a_m|m^a\right)^2
 \le H^{-2a}\left(\sum_n |c_n|n^a\right)^{2q}
 \le A_0^{2q}e^{-34qw^2}.
\]
For the remaining pairs with $m\ne n$ use
\[
 \left|\EE_{I'}(m/n)^{-it}\right|
 \le \frac{2}{|I'|\,|\log(m/n)|}
 \le \frac{2(1+\min(m,n))}{|I'|}.
\]
The last inequality follows from
$\log(1+1/h)\ge1/(1+h)$ for $h>0$.
As $\min(m,n)\le\sqrt{mn}\le H$ here, we obtain
\begin{equation}\label{eq:rawmoment}
 \begin{aligned}
 \left|\EE_{I'}|F(z_t)|^{2q}-\EE|F(X)|^{2q}\right|
 &\ll A_0^{2q}\big(e^{-34qw^2}+\tau^2 T^{-w} e^{22qw^2}\big)\\
 &\ll A_0^{2q}e^{-cqw^2},
 \end{aligned}
\end{equation}
since $wL/(qw^2)\ge\tau/w$.

\subhead{Maximizing over the windows}
Put $\ell=\log q=\tau+O(1)$. We have $y\ge q\ell^8$.
The first random window is $L_y+B(v)-1$. By \eqref{eq:shift}
its norm is
\[
 e^\gamma(\ell+J)+\Rea(B(v)-1)+O(w^2).
\]
The largest real displacement is $\Delta$ by \eqref{eq:overshoot}.
For $j\ge2$ let $b_0$ be the nearest point to $b$ in the closed unit
disk. By \eqref{eq:boundedB}, $|b-b_0|\le1$. The coefficient moduli
of $F_{j,b_0}$ are bounded by those of $L_y-1$. Consequently
\[
 \norm{F_{j,b}(X)}{2q}\le\norm{L_y-1}{2q}+\frac1j
 \le e^\gamma(\ell+J)-\tfrac12+O(w^2).
\]
For a sufficiently large absolute $C_3$, every random norm is at most
\[
 D_{\rm env}=e^\gamma(\ell+J)+\Delta+C_3w^2=A_0+O(1).
\]
By \eqref{eq:rawmoment} and $q/\tau=o(qw^2)$,
\[
 \frac{\EE_{I'}|F(z_t)|^{2q}}{D_{\rm env}^{2q}}
 \le 1+O\!\left(\exp\{-cqw^2+O(q/\tau)\}\right)
 \le 1+O(e^{-cqw^2/2}).
\]
This bound is uniform even when an individual window has a small
random moment.

Cover the disk $|b|\le2$ by squares of side $1/\lceil\tau\rceil$,
choosing a point of $B(\R)$ in every square that meets this image.
The pointwise error is $O(1/\tau)$. The maximum of the resulting
$O(M\tau^2)$ functions has $2q$th norm at most the largest of their
norms times $\exp(O(\log(M\tau^2)/q))$. As
$\log(M\tau^2)=o(q/\tau^2)$, this costs $o(1/\tau)$ in the norm.
By \eqref{eq:rawmoment} and the identity for $\log(\kappa/2)$,
\begin{equation*}\tag{19a}\label{eq:norm}
 \norm{Y}{2q,T}\le\ell+J+d+O(w^2)
       =\tau-1-32w+O(w^2).
\end{equation*}
On $(T,2T)$ the height factor $\sqrt{t/(2T)}$ is at most one.
It follows from \eqref{eq:bridge}, \eqref{eq:norm} and Markov's
inequality that
\[
 \begin{aligned}
 D(\tau)&\le\PP_T(E)+
   \left(\frac{\tau-1-32w+O(w^2)}{\tau-C_1/\tau}\right)^{2q}\\
 &\le\PP_T(E)+\exp\{-\kappa s e^{-32w}(1+32w+O(w^2))\}.
 \end{aligned}
\]
The linear terms cancel since
$e^{-32w}(1+32w)=1-512w^2+O(w^3)$.
Since $\kappa<2$, this proves
$Q_T(\tau)\ge\kappa-O((\log\tau)/\tau)$.

\subsection{A short polynomial for the lower bound}\label{sec:short}
We now choose a new integer $q$ above $\kappa r/2$. Let $A>0$ be
a large fixed constant and set
\[
 m=\lceil\tau\rceil,\qquad
 k=\left\lfloor\frac{\kappa r e^{A/\tau}}{2m}\right\rfloor,\qquad
 q=km,\qquad N=\left\lfloor T^{1/(m+2)}\right\rfloor .
\]
For every fixed $A$, the ratio $q/r$ eventually lies in
$[\kappa/4,\kappa]$. The estimates for the Euler products below
are uniform on this interval. Write $D_j=\norm{L_y}{2j}$ and define
\[
 S(z)=\sum_{\substack{n\le N\\n\in\mathcal S(y)}}\frac{d_k(n)}n z(n),
\]
where $d_k(n)$ counts ordered factorizations into $k$ positive
integers. We shall use $|S(z_t)|^{2m}$ as a weight on $I$.
The choice of $N$ leaves room to estimate its moment of order
$1+1/m$.

\subhead{The cost of moving the exponent}
For $0\le a\le\tau^{-2}$ we claim that
\begin{equation}\label{eq:growth}
 \log\frac{\norm{L_{y,a}}{2q}}{D_q}\le a(\tau+C_2)
\end{equation}
with an absolute constant $C_2$ independent of $A$ and $C$.
For $p\le4q$ the logarithm of the ratio of the local norms is
at most
\[
 \log\frac{1-1/p}{1-p^{-1+a}}
   =\int_0^a\frac{\log p}{p^{1-b}-1}\dd b .
\]
Indeed the quotient $|1-X(p)/p|/|1-X(p)p^{-1+a}|$ is maximal at
$X(p)=1$, as follows by squaring and differentiating with respect
to $\Rea X(p)$. Uniformly for $0\le b\le\tau^{-2}$ we have
\[
 \sum_{p\le4q}\frac{\log p}{p^{1-b}-1}
 =\sum_{p\le4q}\frac{\log p}p+
 O\left(1+b\sum_{p\le4q}\frac{(\log p)^2}p\right)
 \le\tau+O(1).
\]

For $4q<p\le y$ put $x=p^{-1+b}$ and
$u_\nu=\binom{q+\nu-1}{\nu}x^\nu$. Since $qx\le y^{1/\tau^2}/4\le1/2$
for large $\tau$, we have $u_\nu\le(qx)^\nu$.
The local $2q$th moment is $\sum_{\nu\ge0}u_\nu^2$, so
\[
 \frac{\dd}{\dd b}\log\norm{(1-X(p)p^{-1+b})^{-1}}{2q}
 =\frac{\log p}{q}
    \frac{\sum_{\nu\ge1}\nu u_\nu^2}{\sum_{\nu\ge0}u_\nu^2}
 \ll q(\log p)p^{-2+2b}.
\]
The sum over these primes is $O(1)$, since $y^{2/\tau^2}=O(1)$ and
$\sum_{p>4q}(\log p)/p^2\ll1/q$ by partial summation.
Integrating and using independence proves \eqref{eq:growth}.

\subhead{Approximating the weight}
Write $x_0=L/(m+2)$ and $R=\kappa r/2$. For large $\tau$ we have
$\log N\ge x_0-2e^{-x_0}$ and $0\le Re^{A/\tau}-q<m$. Thus
\[
 \frac{\log N}{k}
 \ge \frac{m}{m+2}e^{-A/\tau}\frac L R-\frac{2e^{-x_0}}k
 \ge \tau+C-A-2-O_{A,C}(\tau^{-1}).
\]
In the last step we first used $L/R\ge\tau+C$ from \eqref{eq:range},
then expanded $m/(m+2)=1-2/\tau+O(\tau^{-2})$.
The extra $2$ in the denominator of $x_0$ allows us to take mean
squares of both $S^{m+1}$ and the centered polynomial below.
After fixing $A$ we shall take $C>A+C_2+4$. With $a=\tau^{-2}$,
coefficient comparison on $n>N$ and \eqref{eq:growth} now give
\begin{equation*}\tag{20a}\label{eq:short}
 \norm{L_y^k-S(X)}{2m}
 \le N^{-a}\norm{L_{y,a}}{2q}^k
 \le D_q^k e^{-k/\tau^2}.
\end{equation*}
We also have $\norm{S(X)}{2m}\le D_q^k$ by positivity of the
coefficients of $L_y^k$. Factoring the difference of the $m$th
powers, we apply H\"older's inequality to the $m$ factors in each
term. Together with \eqref{eq:short} this gives
\[
 \norm{S(X)^m-L_y^q}{2}\le m e^{-k/\tau^2}D_q^q .
\]
By Cauchy--Schwarz,
\begin{equation*}\tag{20b}\label{eq:weight}
 \EE\left|\,|S(X)|^{2m}-|L_y|^{2q}\right|
 \le 2m e^{-k/\tau^2}D_q^{2q}.
\end{equation*}
Since $k\asymp e^\tau/\tau$, the relative error here is smaller than
any fixed negative power of $\tau$.

\subsection{Concentration of the Euler product}\label{sec:concentration}
Give the random model the probability measure
$\dd\PP_* = |L_y|^{2q}D_q^{-2q}\dd\PP$. Set
\[
 W=e^{-\gamma}|L_y|,\qquad \ell=\log q,\qquad b_0=\ell+J+1 .
\]
We first prove
\begin{equation*}\tag{20c}\label{eq:concentration}
 \EE_*\big|e^{-\gamma}L_y-b_0\big|^2\ll\tau^{-2}.
\end{equation*}
Put $h=\lfloor q/\tau\rfloor$. Since $k=q/m\le h$, all four orders
$j=q,q\pm h,q+k$ satisfy $\log j=\tau+O(1)$ and $y\ge j(\log j)^8$.
As $W>0$, both signs in the identity
\[
 \EE_*(W/b_0)^{\pm2h}
 = b_0^{\mp2h}\frac{(e^{-\gamma}D_{q\pm h})^{2(q\pm h)}}
                      {(e^{-\gamma}D_q)^{2q}}
\]
involve only positive integer moment orders on the right.
Define $f(t)=t\log(\log t+J+b_1/\log t)$ for large $t$.
Taking logarithms in \eqref{eq:product} gives
\[
 j\log(e^{-\gamma}D_j)=f(j)+O(q/\tau^3).
\]
Writing $g(x)=x+J+b_1/x$, we have
$f'(q)=\log g(\ell)+g'(\ell)/g(\ell)=\log b_0+O(\tau^{-2})$
and $f''(t)\ll 1/(q\tau)$ for $|t-q|\le h$.
It follows that
\[
 \begin{aligned}
 \log\EE_*(W/b_0)^{\pm2h}
 &=2\big(f(q\pm h)-f(q)\mp h\log b_0\big)+O(q/\tau^3)\\
 &=O(q/\tau^3).
 \end{aligned}
\]
In particular, we have used the expansion at three integer orders
without differentiating its remainder.

For fixed $B>0$ and large $\tau$, on $W>b_0+B/\tau$ we have
$2h\log(W/b_0)\ge cBq/\tau^3$. On $W<b_0-B/\tau$ the same inequality
holds with $-2h$ in place of $2h$. Markov's inequality therefore gives
\[
 \PP_*(|W-b_0|>B/\tau)\ll\exp(-cq/\tau^3)
\]
once $B$ is a sufficiently large absolute constant.
Since $W\le e^{-\gamma}B_y\ll\tau$, this proves
$\EE_*(W-b_0)^2\ll\tau^{-2}$. Write $L_y=|L_y|e^{i\Theta}$ with
$\Theta$ the sum of the local arguments. By $|e^{i\Theta}-1|\le|\Theta|$
and \eqref{eq:angle} with cutoff $y$,
\[
 \EE_*\big|e^{-\gamma}L_y-W\big|^2
 \le \norm{W}{\infty}^2\EE_*\Theta^2
 \ll\frac{\tau^2\log\tau}{q}=o(\tau^{-2}).
\]
Combining the radial and angular estimates proves \eqref{eq:concentration}.

\subhead{Transfer by a mean square}
Write
\[
 P(z)=e^{-\gamma}\sum_{\substack{n\le M\\n\in\mathcal S(y)}}\frac{z(n)}n,
 \qquad U(z)=\Rea P(z).
\]
By \eqref{eq:smoothmass}, $P(X)=e^{-\gamma}L_y+O(\tau^{-3})$ uniformly.
Thus \eqref{eq:concentration} gives $\EE_*|P(X)-b_0|^2\ll\tau^{-2}$.
Replacing $|L_y|^{2q}$ by $|S(X)|^{2m}$ costs at most
$O(\tau^2 m e^{-k/\tau^2}D_q^{2q})$ by \eqref{eq:weight}, since
$|P(X)-b_0|\ll\tau$. Hence
\[
 \EE|S(X)|^{2m}=(1+o(1))D_q^{2q},\qquad
 \EE\big[|S(X)|^{2m}|P(X)-b_0|^2\big]\ll D_q^{2q}/\tau^2 .
\]

Apply \eqref{eq:mv} to $S^m$ and $S^m(P-b_0)$. Both polynomials
have length at most $N^mM$, and
\[
 \frac{N^mM}{|I|}\le\tau^2 M\exp\{-2L/(m+2)\}=o(1)
\]
because $\log M=o(L/\tau)$. In each case the sum of the squared
coefficients is the corresponding random mean square. In particular,
the error for $S^m(P-b_0)$ is relative to the centered mean square
itself. This avoids subtracting estimates for separate mixed moments. Since
$(U-b_0)^2\le |P-b_0|^2$, we obtain
\begin{equation}\label{eq:weighted}
 \EE_I|S(z_t)|^{2m}=(1+o(1))D_q^{2q},\qquad
 \frac{\EE_I\big[|S(z_t)|^{2m}(U(z_t)-b_0)^2\big]}
      {\EE_I|S(z_t)|^{2m}}
 \le\frac{C_4}{\tau^2}.
\end{equation}
The constant $C_4$ can be fixed independently of $A$ and $C$.
Indeed the bounds above are uniform for $\kappa/4\le q/r\le\kappa$
and $(\log N)/k\ge\tau+C_2+1$.

\subsection{Removing the weight}\label{sec:remove}
We now fix $A\ge2$ so large that $9C_4/A^2<1/2$ and $A/2>C_1+1$.
We then fix $C>A+C_2+4$ in \eqref{eq:range}. The definition of $q$
and the value of $\kappa$ give
\[
 b_0=\tau-d+\frac A\tau+O(m/r).
\]
On the complement in $I$ of the event
\[
 \mathcal D=\left\{t\in I: U(z_t)>\tau-d+\frac{A}{2\tau}\right\}
\]
we thus have $|U(z_t)-b_0|\ge A/(3\tau)$ for large $\tau$.
By \eqref{eq:weighted} and Chebyshev's inequality,
\[
 \EE_I\big[{\bf1}_{\mathcal D}|S(z_t)|^{2m}\big]
 \ge\tfrac12\EE_I|S(z_t)|^{2m}.
\]
At $v=v_*$ the real part of $e^{-\gamma}F_{1,B(v)}(z_t)$ is
$U(z_t)+d+O(\tau^{-3})$ by \eqref{eq:smoothmass}.
Hence $Y(t)>\tau+A/(2\tau)-O(\tau^{-3})$ on $\mathcal D$.
On $I$ the height factor in \eqref{eq:bridge} is at least
$(1-1/(2\tau^2))^{1/2}$, and
\[
 \tau\left((1-1/(2\tau^2))^{-1/2}-1\right)
 =\frac1{4\tau}+O(\tau^{-3}).
\]
Our choice of $A$ therefore ensures that $m_T(t)>\tau$ for
$t\in\mathcal D\setminus E$.

The polynomial $S^{m+1}$ has length at most
$N^{m+1}\le T^{1-1/(m+2)}$. In particular,
$N^{m+1}/|I|\le\tau^2 T^{-1/(m+2)}=o(1)$. By \eqref{eq:transfer}
and coefficient comparison,
\[
 \EE_I|S(z_t)|^{2m+2}
 \le (1+o(1))\EE|L_y|^{2k(m+1)}
 = (1+o(1))D_{q+k}^{2(q+k)} .
\]
Applying H\"older's inequality with exponents $(m+1)/m$ and $m+1$
to the weighted mass of $\mathcal D$ gives
\begin{equation*}\tag{21a}\label{eq:holder}
 \PP_I(\mathcal D)
 \ge \frac{(\tfrac12\EE_I|S(z_t)|^{2m})^{m+1}}
          {(\EE_I|S(z_t)|^{2m+2})^m}
 \ge e^{-O(m)}\left(\frac{D_q}{D_{q+k}}\right)^{2q(m+1)} .
\end{equation*}

To evaluate this ratio put $v=\log(1+1/m)$, so that
$\log(q+k)=\ell+v$. Subtracting the two expansions in
\eqref{eq:product} gives
\[
 e^{-\gamma}(D_{q+k}-D_q)
   =v+b_1\left(\frac1{\ell+v}-\frac1\ell\right)+O(\tau^{-2})
   =v+O(\tau^{-2}).
\]
Since $v=O(\tau^{-1})$ and $e^{-\gamma}D_q=\tau+O(1)$, we obtain
\[
 \log(D_{q+k}/D_q)=v/\tau+O(\tau^{-3}).
\]
It is important here that the error in \eqref{eq:product} after
the term $b_1/\ell$ is $O(\ell^{-2})$. Using
$(m+1)v=1+O(1/\tau)$ and $2q=\kappa r(1+O_A(1/\tau))$
in \eqref{eq:holder}, we conclude that
\[
 \PP_I(\mathcal D)\ge\exp\{-s(\kappa+O(1/\tau))\}.
\]
The factor $e^{-O(m)}$ costs $o(s/\tau)$ in the logarithm.
Finally, $\PP_T(E)$ is measured on the full interval, and
\[
 D(\tau)\ge\tau^{-2}\PP_I(\mathcal D)-\PP_T(E).
\]
By \eqref{eq:bridge}, the ratio of the subtracted term to the first
is
\[
 \ll\tau^4 e^{-(2-\kappa+o(1))s}
   +\tau^2\exp\{-cQ\log\tau+(\kappa+o(1))s\}=o(1).
\]
Since $\log\tau=o(s/\tau)$, this proves $Q_T(\tau)\le\kappa+O(1/\tau)$.
Together with Section~\ref{sec:upper} this proves
Theorem~\ref{thm:main}.
\hfill$\square$

\appendix
\section{The limiting distribution at a fixed threshold}\label{sec:limit}
For the random multiplicative function of Section~\ref{sec:random}, set
\[
 H=\sup_{k\ge1}\sup_{v\in\R}
   \left|\sum_{m>k}\frac{X(m)}m+\frac{X(k)}k B(v)\right|.
\]
The series converges almost surely, as shown below.
Put $[z]_0^1=\min(1,\max(0,z))$.

\begin{proposition}\label{prop:limit}
Let $U$ be uniform on $(1,2)$ and independent of $X$. Under $\PP_T$,
\[
 m_T(t)\ \Longrightarrow\ e^{-\gamma}\sqrt{U/2}\,H
 \qquad (T\to\infty).
\]
In particular,
\[
 \sup_{\tau\ge0}|D(\tau)-G(\tau)|\longrightarrow0,\qquad
 G(\tau)=\EE\left[\left[2-\frac{2e^{2\gamma}\tau^2}{H^2}\right]_0^1\right].
\]
\end{proposition}
\begin{proof}
First fix $K$. The vector $(t/T,(p^{-it})_{p\le K})$ converges in
law to $(U,(X(p))_{p\le K})$. In fact, for every nonzero integral
vector $(h_p)_{p\le K}$ the frequency
$\xi=\sum_{p\le K}h_p\log p$ is nonzero by unique factorization.
For $g$ continuous on $[1,2]$, the Riemann--Lebesgue lemma gives
\[
 \frac1T\int_T^{2T}g(t/T)e^{-it\xi}\dd t
   =\int_1^2g(w)e^{-iT w\xi}\dd w\longrightarrow0 .
\]
The zero frequency gives $\int_1^2g(w)\dd w$. Trigonometric
approximation in the prime coordinates proves the joint convergence.
Since \eqref{eq:boundedB} bounds the effect of a change in these
coordinates uniformly in $v$, $H_K$ is continuous on the finite torus.
By \eqref{eq:stat} it follows that
\[
 M_{T,K}(t)/\sqrt T\ \Longrightarrow\ \sqrt{U/(2\pi)}\,H_K(X).
\]

On the block $(2^j,2^{j+1}]$ let $A_j$ be the maximum modulus of a
partial sum of $X(m)/m$ starting at the left endpoint. Each initial
interval is a disjoint union of at most one dyadic interval of each of
$j+1$ lengths. For any one length, the expected sum of the squared
moduli of the sums over its partition is
$\sum_{2^j<m\le2^{j+1}}m^{-2}\le2^{-j}$ by orthogonality.
Bounding the maximum at that scale by the square root of the sum of
squares, and adding over scales, gives
$\norm{A_j}{2}\le(j+1)2^{-j/2}$.
Thus $\sum_j A_j<\infty$ almost surely, and the series converges.

Put $R_k=\sum_{m>k}X(m)/m$. For $k\le K$ the finite and infinite
windows differ by $R_K$ before taking absolute values. For $k>K$ use
\eqref{eq:boundedB}. We obtain
\[
 |H-H_K(X)|\le
 \max\left\{|R_K|,\ \sup_{k>K}|R_k|+\frac2{K+1}\right\}
 \longrightarrow0\quad\text{almost surely}.
\]
In fact, bounding $\sup_{k\ge K}|R_k|$ by
$2\sum_{j\ge\lfloor\log K/\log2\rfloor} A_j$ gives
$\EE|H-H_K(X)|\ll\log(2K)/\sqrt K$. For a bounded $1$-Lipschitz
test function, \eqref{eq:initial} bounds the effect of replacing
$M_T/\sqrt T$ by $M_{T,K}/\sqrt T$ by $O(K^{-1/2})$. We can therefore
first let $T\to\infty$ at fixed $K$, then let $K\to\infty$.
Multiplication by $\sqrt\pi e^{-\gamma}$ gives the asserted weak limit.

The two values $B(v_*)$ and $B(-v_*)$ differ in real part by
$1+2\Delta$. Taking $k=1$ shows $H\ge1/2+\Delta$. Conditional on $H$,
the limit exceeds $\tau\ge0$ precisely when
$U>2e^{2\gamma}\tau^2/H^2$, which gives $G$. The conditional density
at $w$ is
\[
 \frac{4e^{2\gamma}w}{H^2}
 \,{\bf1}_{\{e^{-\gamma}H/\sqrt2<w<e^{-\gamma}H\}} .
\]
It is bounded by $4e^\gamma/(1/2+\Delta)$. In particular the
limiting distribution is continuous, and convergence of the
distribution functions is uniform.
\end{proof}

The tail of the limit satisfies the same two bounds. Fix $\tau$
sufficiently large and let $T\to\infty$ in \eqref{eq:main}. The
uniform bounds on $Q_T(\tau)$ imply $0<G(\tau)<1$, and hence
\[
 -C'\frac{\log\tau}{\tau}
 \le\frac{\tau}{e^\tau}\log\frac1{G(\tau)}-\kappa
 \le\frac{C'}{\tau}.
\]
This justifies the asymptotic for $G$ used in the discussion of
Conjecture~\ref{conj:max}.

\section{Numerical verification of the constants}\label{sec:numeric}
We detail the error bounds behind \eqref{eq:enclosures}. The
accompanying file \texttt{verify\_constants.py} uses only the Python
standard library. Write $F(v)=\log I_0(v)$ on $[0,2]$ and
$F(v)=\log I_0(v)-v$ on $[2,\infty)$, using separate one-sided
values at $2$ when integrating $g(v)=F(v)/v^2$. Put $a=2^{-8}$
and $X=512$.

\subhead{The two ends of the integral}
From $1+v^2/4\le I_0(v)\le e^{v^2/4}$ we get
\[
 \frac a4-\frac{a^3}{96}\le\int_0^a g(v)\dd v\le\frac a4 .
\]
For $v\ge X$, use $u=2\sqrt v\sin(\theta/2)$ in the integral for $I_0$.
Then
\[
 A(v)=e^{-v}I_0(v)\sqrt{2\pi v}
  =\sqrt{\frac2\pi}\int_0^{2\sqrt v}
   \frac{e^{-u^2/2}}{\sqrt{1-u^2/(4v)}}\dd u.
\]
For $0\le x<1$, $(1-x)^{-1/2}\ge1+x/2$. For $0\le x\le1/2$ the
binomial series also gives $(1-x)^{-1/2}\le1+x/2+x^2$.
Use these estimates with $x=u^2/(4v)$. For the lower bound,
extending the first two terms beyond $2\sqrt v$ costs at most
$2e^{-2v}/\sqrt v$ by integration by parts. For the upper bound,
on $u\ge\sqrt{2v}$ bound the exponential by $e^{-v}$ and integrate
the remaining weight. The second and fourth moments of the half-normal
distribution are $1$ and $3$, respectively. We obtain
\[
 1+\frac1{8v}-\frac{2e^{-2v}}{\sqrt v}
 \le A(v)\le 1+\frac1{8v}+\frac3{16v^2}+\sqrt{2\pi v}\,e^{-v}.
\]
It follows that $|\log A(v)-1/(8v)|\le v^{-2}$. Thus
\[
 \left|\int_X^\infty g(v)\dd v+
    \frac{1+\log(2\pi X)}{2X}-\frac1{16X^2}\right|
 \le\frac1{3X^3}.
\]

\subhead{The finite integral}
On each $[b,2b]$, $b=2^j$, $-8\le j\le8$, use composite Simpson
quadrature with $N=4096$ equal subintervals. Under the probability
measure proportional to $e^{v\cos\theta}\dd\theta$ on $[0,\pi]$,
the derivatives of $\log I_0(v)$ are the cumulants of $Z=\cos\theta$.
The mean is nonnegative by the power series for $I_0'$. Hence
$|F|\le v$, $|F'|\le1$ and $0\le F''\le1$. The centered variable
$Z-\EE Z$ has modulus at most two and variance at most one.
Its third moment has modulus at most two and its fourth moment is
at most four. Subtracting three times the squared variance from the
fourth moment gives $|F^{(4)}|\le4$. Consequently
\[
 |g^{(4)}(v)|\le 4v^{-2}+16v^{-3}+36v^{-4}+216v^{-5}.
\]
The total quadrature error is bounded by
\[
 \frac1{180N^4}\sum_{j=-8}^{8}
   \bigl(4\cdot2^{3j}+16\cdot2^{2j}+36\cdot2^j+216\bigr)
   <1.542\cdot10^{-9}.
\]
At each rational node $v$, sum the positive series for $I_0$ up to
index $\lceil v\rceil+34$. The ratio of each subsequent term to its
predecessor is at most $1/4$, so twice the first omitted term suffices
for the remainder. The program encloses each term by rounding its
recurrence down and up after scaling by $10^{42}$.

\subhead{The Fresnel term and rounding}
Substitution of $v=v_*w$ in \eqref{eq:constants} gives, with $z=3\pi/4$,
\[
 \Delta=-\tfrac12+\sqrt{3/8}\int_0^1
   \bigl(\cos(zw^2)+\sin(zw^2)\bigr)\dd w .
\]
Use the two Taylor polynomials of degree $32$ in $zw^2$ and
integrate term by term. The combined error in the integral is at most
$2z^{33}/(67\cdot33!)$. We use
$\pi=16\arctan(1/5)-4\arctan(1/239)$ with $32$ terms of each
alternating series and the first omitted term as error bound.
For $n=10^5$, Euler--Maclaurin gives
\[
 0<\gamma-\left(\sum_{k\le n}\frac1k-\log n-\frac1{2n}\right)
 <\frac1{12n^2}.
\]
The program uses $45$ decimal digits and directed rounding for
arithmetic operations. For logarithms, exponentials and square roots
it widens the correctly rounded result to the adjacent representable
numbers. It forms $C_0=1+J-\log 2+e^{-\gamma}\Delta$ and computes
$\kappa=e^{-C_0}$ and $\log(2/\kappa)=\log 2+C_0$ before rounding
any displayed endpoints.

\subhead{Independent checks}
As a numerical check, let $R_0(v)=I_1(v)/I_0(v)$. Integration by
parts on the two sides of $2$ gives
\[
 J=-1+\int_0^1\frac{R_0(2x)+R_0(2/x)-1}{x}\dd x .
\]
The boundary at $2$ contributes $-1$. The program
\texttt{cross\_checks.py} uses this identity and the Fresnel integrals
to check the constants independently. It also evaluates $J_1$ both
directly and by parts, giving $b_1\approx-1.53301983$. These
comparisons use \texttt{mpmath}. The script uses rational arithmetic
to check finite examples of the product cutoff, the truncated powers,
the comparison of the real and complex second moments, and the local
logarithmic derivatives. The file \texttt{cutoff\_checks.py} checks
the local bounds and the expansion at the boundary in
Proposition~\ref{prop:transition}. All quoted numerical enclosures
use the interval calculation in \texttt{verify\_constants.py}.

\goodbreak
\section{The two truncations near the endpoint}\label{sec:cutoffs}

We examine the choices of moment order in Sections~\ref{sec:upper}
and~\ref{sec:short}. The estimates below concern the two truncations
used in the proof. They leave open the question of how far the
distribution law itself extends. Write
\[
 L=\log T,\qquad R=\tfrac{\kappa}{2}e^\tau,\qquad
 y=e^\tau\tau^{10},\qquad w=\sqrt{(\log\tau)/\tau},\qquad A_0=e^\gamma\tau .
\]

\subhead{The absolute sum over large products}
Consider the first window at $v=0$. Since $B(0)=1/2$, we have
$F_{1,B(0)}(X)=L_y-1/2$. Its coefficients $c_n$ are nonnegative.
For each positive integer $q$ write
\[
 (L_y-1/2)^q=\sum_{u\ge1}a_u X(u),\qquad
 \mathcal M(q,H)=\sum_{\substack{u\ne v\\uv>H^2}}a_ua_v .
\]
This is the absolute coefficient sum before inserting the oscillatory
average in \eqref{eq:rawmoment}.

\begin{proposition}\label{prop:mass}
Suppose that $\tau\to\infty$ and $L/R=\tau+O(\log\tau)$.
For $0\le\beta,\eta\le D$ with $D$ fixed, put
$q=\lfloor R e^{-\beta w}\rfloor$, $H=T^{1-\eta w}$ and
$c=\max\{\beta-\eta,0\}$. Then
\begin{equation}\label{eq:absmass}
 \frac{1}{2q}\log\frac{\mathcal M(q,H)}{A_0^{2q}}
 =(10-c^2)w^2-\frac{e^{-\gamma}}{2\tau}+O(w^3).
\end{equation}
\end{proposition}

\begin{proof}
Put $V=B_y-1/2$ and choose an integer $n$ with probability $c_n/V$.
Set $Z=(\log n-\tau)/\tau$ and $\psi(\lambda)=\log\EE e^{\lambda Z}$.
To compute the first two moments of $Z$, consider the auxiliary law
assigning probability $1/(nB_y)$ to $n\in\mathcal S(y)$. Under this
law the prime exponents are independent geometric variables, so
\[
 \begin{aligned}
 \EE\log n&=\sum_{p\le y}\frac{\log p}{p-1}=\log y+O(1),\\
 \operatorname{Var}(\log n)&=\sum_{p\le y}\frac{p(\log p)^2}{(p-1)^2}
 =\tfrac12(\log y)^2+O(\log y),
 \end{aligned}
\]
by Mertens' estimates and partial summation. Changing the coefficient
of $1$ from $1$ to $1/2$ and renormalizing changes the first two
moments of $Z$ by $O(1/\tau)$, since $B_y\asymp\tau$ and $Z=-1$
at $n=1$. Thus under the law $c_n/V$,
\[
 \EE Z=O(w^2),\qquad \operatorname{Var}(Z)=\tfrac12+O(w^2).
\]
Also $Z\ge-1$ and $\EE e^Z=e^{-1}(B_y(1/\tau)-1/2)/V\ll1$,
since $\sum_{p\le y}(p^{1/\tau}-1)/p\ll(\log y)/\tau$ and the higher
prime powers contribute $O(1)$. Hence $\psi'''$ is uniformly bounded
near zero. For $\lambda=O(w)$ we obtain
\[
 \psi(\lambda)=\lambda^2/4+O(w^3),\qquad
 \psi'(\lambda)=\lambda/2+O(w^2),\qquad \psi''(\lambda)\ll1.
\]

Take $2q$ independent samples. Let $u$ and $v$ be the products of
the first and last $q$ integers and let $\bar Z$ be the sample mean.
Then $\mathcal M(q,H)/V^{2q}$ is the probability of
\[
 u\ne v,\qquad
 \bar Z>\frac{\log H}{q\tau}-1=(\beta-\eta)w+O(w^2).
\]
Applying Markov's inequality to $e^{2q\lambda\bar Z}$ with $\lambda=2cw$
bounds the logarithm of this probability divided by $2q$ from above
by $-c^2w^2+O(w^3)$.

For a lower bound tilt each sample by $e^{\lambda Z-\psi(\lambda)}$
with $\lambda=2cw+2Kw^2$, where $K$ is a sufficiently large fixed
constant. The new mean is $\psi'(\lambda)=cw+Kw^2+O(w^2)$, with the
error constant fixed first on $|\lambda|\le(2D+1)w$. Thus
$|\bar Z-\psi'(\lambda)|\le w^2$ implies the required strict inequality.
The probability of leaving this interval is $O(1/(qw^4))$ by
Chebyshev's inequality. Conditional on the first $2q-1$ samples,
at most one value of the last integer gives $u=v$. Its tilted
probability is at most $1/(B_y(\lambda/\tau)-1/2)\ll1/\tau$.
Consequently the interval and $u\ne v$ hold together with tilted
probability $1-o(1)$. Returning to the original measure gives
\[
 \frac1{2q}\log\frac{\mathcal M(q,H)}{V^{2q}}
 \ge \psi(\lambda)-\lambda\big(\psi'(\lambda)+w^2\big)+o(w^3)
 =-c^2w^2+O(w^3).
\]
The estimate for $\log B_q$ in the proof of Lemma~\ref{lem:shift},
applied at $y$, gives $B_y=e^\gamma\log y+O(\tau^{-3})$.
Thus $\log(V/A_0)=10w^2-e^{-\gamma}/(2\tau)+O(w^4)$, proving
\eqref{eq:absmass}.
\end{proof}

Both $\tau=\tau_+(T)$ and equality in \eqref{eq:range} satisfy the
hypothesis of Proposition~\ref{prop:mass}. For $\beta=0$ the absolute
sum in \eqref{eq:absmass} is exponentially large relative to
$A_0^{2q}$. For $(\beta,\eta)=(32,1)$ the coefficient of $w^2$ is
$-951$. To compare with the common bound $D_{\rm env}$ from
Section~\ref{sec:upper}, note that
$\log(D_{\rm env}/A_0)=-1/\tau+O(w^3)$ uniformly for bounded $\beta$.
For $c=\sqrt{10}+\xi/\log\tau$ with $\xi$ fixed, \eqref{eq:absmass} gives
\[
 \frac{\tau}{2q}\log\frac{\mathcal M(q,H)}{D_{\rm env}^{2q}}
 =1-\tfrac12e^{-\gamma}-2\sqrt{10}\,\xi
    -\frac{\xi^2}{\log\tau}+O(\tau w^3).
\]
At $\xi=0$ this is positive, whereas at
$\xi=(1-e^{-\gamma}/2)/(2\sqrt{10})$ it is negative since
$\tau w^3=o(1/\log\tau)$. These comparisons concern the absolute
coefficient sum. They give no lower bound for the error after averaging
over the heights.

\subhead{The mass retained by the short polynomial}
We now drop \eqref{eq:range} and keep the definitions of $m,k,q,N,S$
and $D_q$ from Section~\ref{sec:short}, with $A>0$ fixed.

\begin{proposition}\label{prop:shortloss}
Put $h=\tau-L/R$. If $h\to+\infty$, then
\begin{equation}\label{eq:loss}
 \frac{\EE|S(X)|^{2m}}{D_q^{2q}}
 \le \exp\!\left\{\big(-2+O(1/h)\big)\frac{qh^2}{\tau^2}\right\}.
\end{equation}
In particular, for $\tau=\tau_+(T)+\delta$ with $\delta>0$ fixed,
the exponent is $(-2(1-e^{-\delta})^2+o(1))q$. In both cases the left
side of \eqref{eq:weight} divided by $D_q^{2q}$ tends to one.
\end{proposition}

\begin{proof}
Put $a=2h/\tau^2$, so $0<a<2/\tau$ eventually. Since $A>0$ is
fixed, $q=Re^{A/\tau}+O(m)\ge R$ for large $\tau$. Thus
\[
 \frac{\log N}{k}\le\frac{m}{m+2}\frac{L}{q}\le\tau-h .
\]
For each $p\le y$ and $b<1$ write $x=p^{-1+b}$,
$u_\nu=\binom{q+\nu-1}{\nu}x^\nu$ and
$\mu_p=\sum_{\nu\ge0}\nu u_\nu^2/\sum_{\nu\ge0}u_\nu^2$.
Multiplying $(\nu+1)u_{\nu+1}=x(q+\nu)u_\nu$ by $u_\nu$ and summing gives
\[
 x(q+\mu_p)=
 \frac{\sum_{\nu\ge0}(\nu+1)u_\nu u_{\nu+1}}{\sum_{\nu\ge0}u_\nu^2}
 \le\mu_p+\tfrac12 ,
 \qquad \mu_p\ge qx-\tfrac12 .
\]
Set $F(b)=\log\norm{L_{y,b}}{2q}$. For $-a\le b\le0$ we obtain
\[
 \begin{aligned}
 F'(b)&=\sum_{p\le y}(\log p)\frac{\mu_p}{q}
 \ge\sum_{p\le q}(\log p)\left(p^{-1+b}-\frac{1}{2q}\right)\\
 &\ge\log q+\frac b2(\log q)^2-O(1)
 \ge\tau+\frac b2\tau^2-O(1).
 \end{aligned}
\]
Here we used $p^b\ge1+b\log p$,
$\sum_{p\le q}(\log p)^2/p=\tfrac12(\log q)^2+O(\log q)$
and $\log q=\tau+O(1)$. On $n\le N$ coefficient comparison gives
$\norm{S(X)}{2m}\le N^a\norm{L_{y,-a}}{2q}^k$.
Integrating the derivative bound from $-a$ to zero now yields
\[
 \frac1{2q}\log\frac{\EE|S(X)|^{2m}}{D_q^{2q}}
 \le a\frac{\log N}{k}+F(-a)-F(0)
 \le -ah+\tfrac14a^2\tau^2+O(a)
 =\frac{-h^2+O(h)}{\tau^2}.
\]
For the fixed shift, $L/R=e^{-\delta}\log_2T$ and $h/\tau\to1-e^{-\delta}$.
The last assertion follows from the triangle and reverse triangle
inequalities in $L^1$.
\end{proof}

\goodbreak
\subhead{The endpoint of the implicit range}
Let $\tau_C$ denote the solution of equality in \eqref{eq:range}
and put $t_2=\log_2T$. Then
\[
 \tau_C-\tau_+(T)
 =\frac{\log t_2-\log(2/\kappa)-C}{t_2}
       +O_C\!\left(\frac{(\log t_2)^2}{t_2^2}\right).
\]
Indeed $v=\tau_C-\tau_+(T)$ solves $t_2e^{-v}=\tau_+(T)+C+v$.
Monotonicity first gives $0<v<2(\log t_2)/t_2$ for large $T$,
and Taylor expansion gives the formula.
For any fixed $0<\epsilon<1$, taking
$\tau=\tau_+(T)+(1\pm\epsilon)(\log t_2)/t_2$ gives
$\tau-L/R=\pm\epsilon\log t_2+O(1)$. The minus sign places $\tau$
in \eqref{eq:range}, while the plus sign gives the loss in
Proposition~\ref{prop:shortloss}.

\goodbreak
\subhead{The transition for a fixed weight}
We now determine the constant term in the cutoff for $S$. Recall
that $d=e^{-\gamma}\Delta$ and $q=m\lfloor Re^{A/\tau}/m\rfloor$.
Write
\[
 B_*=A+2-\gamma-d,\qquad
 P_S=\frac{\EE|S(X)|^{2m}}{D_q^{2q}},\qquad
 E_S=\frac{\EE\big|\,|S(X)|^{2m}-|L_y|^{2q}\big|}{D_q^{2q}} .
\]
Here $1.3271980752<B_*-A<1.3271980753$ by Appendix~\ref{sec:numeric}.
By coefficient comparison $0\le P_S\le1$, and
$1-P_S\le E_S\le 1+P_S$.

\begin{proposition}\label{prop:transition}
Fix $A>0$ and let $\tau\to\infty$. For each fixed $g>0$ we have
\begin{align}
 L/R\ge\tau+B_*+g\quad &\Longrightarrow\quad
 E_S\le 2m\exp\!\left\{(-g^2+o(1))k/\tau^2\right\},\label{eq:keep}\\
 L/R\le\tau+B_*-g\quad &\Longrightarrow\quad
 P_S\le \exp\!\left\{(-2g^2+o(1))q/\tau^2\right\}.\label{eq:discard}
\end{align}
If $A\ge2$ and $L/R=\tau+B_*+o(1/\tau)$, then
\begin{equation}\label{eq:critical}
 P_S\le \exp(-q/\tau^4)
\end{equation}
for all sufficiently large $\tau$.
\end{proposition}

\begin{proof}
We first refine the derivative estimate in the proof of
Proposition~\ref{prop:shortloss}. For any fixed $D>0$ we claim that,
uniformly for $|b|\le D/\tau^2$,
\begin{equation}\label{eq:deriv}
 F'(b)=\tau-\gamma-d+\frac A\tau+\frac{b\tau^2}2
       +O_{A,D}\big(\tau^{-2}+|b|\tau\big).
\end{equation}
For comparison put
\[
 P_0(b)=\sum_{p\le q}\frac{\log p}{p^{1-b}-1}.
\]
At $b=0$, separating the prime powers $p^\nu>q$ according as
$p\le\sqrt q$ or $p>\sqrt q$ gives
\[
 P_0(0)=\sum_{n\le q}\frac{\Lambda(n)}n+O(q^{-1/2}\log q)
       =\log q-\gamma+O(\tau^{-2}),
\]
where $\Lambda$ is the von Mangoldt function. Indeed, partial
summation of the prime number theorem with error $O(x/\log^5 x)$
gives the last expansion with a constant term. Integrating the
partial sums against $s x^{-1-s}\dd x$ on $[1,\infty)$ and comparing
with $-\zeta'(1+s)/\zeta(1+s)=1/s-\gamma+O(s)$ as $s\downarrow0$
identifies the constant. Also
$P_0'(0)=\tfrac12\log^2q+O(\log q)$ and
$P_0''(b)\ll_D\log^3q$, by partial summation. Thus
\[
 P_0(b)=\log q-\gamma+\tfrac12 b\tau^2
           +O_D(\tau^{-2}+|b|\tau).
\]

We evaluate $F'(b)-P_0(b)$ using the local quantities $x$ and $\mu_p$
above. Differentiating the local integral shows that $\mu_p/q$ is the
mean of $\Rea(xe^{i\theta}/(1-xe^{i\theta}))$ under the density
proportional to $|1-xe^{i\theta}|^{-2q}$ on $[-\pi,\pi]$. The integrand is
at most $x/(1-x)$. This and the inequality $x(q+\mu_p)\le\mu_p+1/2$ give
\[
 0\le\frac{x}{1-x}-\frac{\mu_p}{q}\le\frac{1}{2q(1-x)} .
\]
Consequently the primes $p\le q/\tau^2$ contribute $O(\tau^{-2})$
to the difference. For $q\tau^2<p\le y$, the bound
$\mu_p\ll(qx)^2$ from the local series gives the same total error,
since $y^{2|b|}\ll_D1$ and
$q\sum_{p>q\tau^2}(\log p)/p^2\ll\tau^{-2}$.

In the remaining range $q/\tau^2<p\le q\tau^2$ we have
$qx^2\ll_D\tau^4/q$. The local density before normalization is
$\exp(2qx\cos\theta+O(qx^2))$. Hence, with $R_0=I_1/I_0$,
\[
 \frac{\mu_p}{q}=xR_0(2qx)+O(x^2+qx^3).
\]
The function $R_0(v)$ is increasing, since its derivative is the
variance of $\cos\theta$ under the density proportional to
$e^{v\cos\theta}$. Thus
$u^b(R_0(2qu^{b-1})-{\bf1}_{u\le q})$ is bounded and has bounded
total variation on this range, uniformly in $b$. The prime number
theorem and partial summation now give
\[
 F'(b)-P_0(b)=\int_{q/\tau^2}^{q\tau^2}
 u^b\big(R_0(2qu^{b-1})-{\bf1}_{u\le q}\big)\frac{\dd u}{u}
 +O_D(\tau^{-2}).
\]
Indeed, $x/(1-x)=x+O(x^2)$ here. The local errors, weighted by
$\log p$, sum to $O_D(\tau^4\log\tau/q)$. For any subinterval $(a,z]$
of this range, the prime number theorem gives
$\sum_{a<p\le z}(\log p)/p=\log(z/a)+O(\tau^{-4})$, so the bounded
variation estimate applies also across the jump at $q$.

Put $v=2qu^{b-1}$, so that $\dd u/u=-\dd v/((1-b)v)$ and the jump
is at $2q^b$. We have $R_0(v)\ll v$ at zero and $1-R_0(v)\ll 1/v$
at infinity. The latter follows by averaging $1-\cos\theta$ with
weight $e^{-v(1-\cos\theta)}$ and using $1-\cos\theta\asymp\theta^2$
on $[-\pi,\pi]$. In particular,
\[
 \int_0^\infty |R_0(v)-{\bf1}_{v\ge 2q^b}|\frac{\dd v}{v}\ll_D 1,
 \qquad \frac{u^b}{1-b}=1+O_D(|b|\tau)
 \quad(q/\tau^2\le u\le q\tau^2).
\]
Moving the jump to $2$ costs $|\log(q^b)|\ll |b|\tau$. The two
endpoints in $v$ have orders $\tau^{-2}$ and $\tau^2$, so the tails
contribute $O_D(\tau^{-2})$. By integration by parts
on the two sides of $2$,
\[
 \int_0^\infty\big(R_0(v)-{\bf1}_{v\ge2}\big)\frac{\dd v}{v}=1+J .
\]
This proves \eqref{eq:deriv}, since
$\log q=\tau-1-J-d+A/\tau+O_A(m/e^\tau)$.

Write $z=(\log N)/k$. Integrating \eqref{eq:deriv} yields
\begin{equation}\label{eq:cost}
 F(b)-F(0)-bz
 =b\left(\tau-\gamma-d+\frac A\tau-z\right)
   +\frac{b^2\tau^2}{4}+O_{A,D}(|b|\tau^{-2}+b^2\tau).
\end{equation}
The sign of $b$ selects the part of the series to which we apply
coefficient comparison. Since $(n/N)^b\ge1$ on $n>N$ if $b>0$
and on $n\le N$ if $b<0$, we have
\[
 \begin{aligned}
 \frac1k\log\frac{\norm{L_y^k-S(X)}{2m}}{D_q^k}
     &\le F(b)-F(0)-bz &&(b>0),\\
 \frac1{2q}\log P_S
     &\le F(b)-F(0)-bz &&(b<0).
 \end{aligned}
\]

At $L/R=\tau+B_* \pm g$, the integer parts in $N$ and $k$ give
\[
 z=\frac{m}{m+2}e^{-A/\tau}(\tau+B_*\pm g)+O_{A,g}(\tau^{-2})
   =\tau-\gamma-d\pm g+O_{A,g}(\tau^{-1}).
\]
Indeed $\log N=L/(m+2)+O(e^{-L/(m+2)})$ and
$q=Re^{A/\tau}+O(m)$. Choose $D>2g+2$ and $b=\pm2g/\tau^2$ with the
corresponding sign. The right side of \eqref{eq:cost} is then
$(-g^2+o(1))/\tau^2$. The bounds persist on the respective half-lines
because $z$ increases weakly with $L$ at fixed $\tau$. For the positive
sign the factorization of the difference of powers used in
\eqref{eq:weight} gives \eqref{eq:keep}. The negative sign gives
\eqref{eq:discard} directly.

Finally, suppose $L/R=\tau+B_*+o(1/\tau)$. Put
$\omega=\lceil\tau\rceil-\tau$. Keeping the next term in the expansion
of $m/(m+2)=1-2/\tau+(4+2\omega)/\tau^2+O(\tau^{-3})$ gives
\[
 z-\left(\tau-\gamma-d+\frac A\tau\right)
 =\frac{2\omega+(A+2)(\gamma+d)-3A-A^2/2+o(1)}{\tau}.
\]
For $A\ge2$, the inequalities $\omega<1$ and $\gamma+d<1$ give
\[
 2\omega+(A+2)(\gamma+d)-3A-A^2/2
 < 4-2A-A^2/2\le -2 .
\]
Taking $b=-2/\tau^3$ in \eqref{eq:cost} gives
$(2q)^{-1}\log P_S\le(-3+o(1))/\tau^4$, proving \eqref{eq:critical}.
\end{proof}

The precision at the boundary matters. The weaker assumption
$L/R=\tau+B_*+o(1)$ allows both $P_S\to1$ and $P_S\to0$ along
sequences. Indeed, take $g=1/j$ in \eqref{eq:keep} and \eqref{eq:discard}
and then choose $\tau$ sufficiently large for each $j$.
These estimates describe the effect of truncating $L_y^k$ at
$N=\lfloor T^{1/(m+2)}\rfloor$ for fixed $A$. The maximal range of
the distribution law in Theorem~\ref{thm:main} remains open.

\end{document}